\documentclass[final,hidelinks,onefignum,onetabnum]{siamart251216}

\usepackage{amsfonts, amssymb, mathtools}
\usepackage{graphicx}
\graphicspath{{figs/}}
\usepackage[caption=false]{subfig}
\usepackage{enumitem}
\usepackage{algorithm}
\usepackage{algpseudocode}
\usepackage[indLines]{algpseudocodex}
\usepackage{tikz}
\usetikzlibrary{
	arrows.meta,
	backgrounds,
	fit,
	positioning,
	shapes.geometric
}

\setlist[enumerate]{leftmargin=.5in}
\setlist[itemize]{leftmargin=.5in}

\newcommand{\gen}[1]{\left\langle#1\right\rangle}
\newcommand{\norm}[1]{\left\lVert#1\right\rVert}
\newcommand{\R}{\mathbb{R}}
\newcommand{\X}{\mathcal{X}}

\newcommand{\LC}{\mathcal{L}}

\newcommand{\D}{\mathcal{D}}

\newcommand{\weakto}{\rightharpoonup}

\DeclareMathOperator*{\argmax}{arg\,max}
\DeclareMathOperator*{\argmin}{arg\,min}
\DeclareMathOperator{\co}{co}
\DeclareMathOperator{\diag}{diag}

\newcommand{\U}{\mathcal{U}}
\newcommand{\Z}{\mathcal{Z}}
\newcommand{\K}{\mathbb{R}^d}

\newsiamremark{assumption}{Assumption}
\newsiamremark{example}{Example}
\crefname{assumption}{Assumption}{Assumptions}
\crefname{example}{Example}{Examples}

\headers{Worst-Case Actuator Design for Semilinear Systems}{T. R. Newton and K. Morris}

\title{Worst-Case Actuator Design for Semilinear Systems
\thanks{
\funding{This work was supported by a Discovery Grant from the Natural Sciences and Engineering Research Council of Canada (NSERC).}}}

\author{Thomas Robert Newton\thanks{Department of Applied Mathematics, University of Waterloo, Waterloo, ON N2L 3G1, Canada
		(\email{tnewton@uwaterloo.ca}, \email{kmorris@uwaterloo.ca}).}
	\and Kirsten Morris\footnotemark[2]}

\ifpdf
\hypersetup{
	pdftitle={Worst-Case Actuator Design for Semilinear Systems},
	pdfauthor={T. R. Newton and K. Morris}
}
\fi

\begin{document}
	
	\maketitle
	
	\begin{abstract}
		We consider worst-case optimal actuator design for infinite-dimensional semilinear control systems. The actuator is designed before the initial condition is realized, while the controller is optimized afterward, resulting in a nested min--max--min problem. We establish the existence of worst-case initial conditions and optimal designs and show that the problem generally does not admit a saddle point solution. Since the worst-case objective may be nonsmooth, we use Clarke differentiation, Danskin results, and adjoint sensitivities to derive first-order optimality conditions. These conditions become tight when the optimal control is unique. We then develop a numerical method combining a multistart worst-case initial-condition oracle with a quadratic BFGS bundle method. Numerical experiments on linear and nonlinear distributed-parameter systems, including an Euler--Bernoulli beam and a two-dimensional Burgers equation, demonstrate the method.
	\end{abstract}
	
	
	
	\section{Introduction}
	
	Optimal actuator design is a co-design problem in which the actuator configuration is optimized jointly with the controller \cite{CtrlDsgn_Morris_2020,CoDesignRev_HerberAllison_2018}. The appropriate choice of location, or shape, of an actuator can substantially improve controller performance and reduce control effort \cite{OptActLocCrit_YangMorris_2015}. The problem arises in many engineering applications ranging from aerospace systems and the control of flexible structures \cite{ActSnsLoc_NASA_Kincaid_1999,Rev_SmartStructAct_Frecker_2003,Rev_IO_Jager_2001}.
	
	For linear systems the literature is well developed. In finite dimensions, actuator design has been formulated with objectives based on linear-quadratic regulators (LQR), controllability metrics, and control-energy criteria \cite{CVXActLoc_Geromel_1989,ActSnsLoc_Crit_Aguiar_2016,ActLoc_CtrlEnergy_Jadbabaie_2015,ActSnsLoc_CmpxNet_Barabasi_2016}. These formulations have motivated computational methods based on convex optimization, branch-and-bound methods, and distributed optimization \cite{LQR_ActLocAlgo_DarivandiMorrisKhajepour_2013,SnsLoc_Net_BB_Narasimhan_2013,ActSnsLoc_ADMM_Lou_2014,ActLoc_AlgoBB_Azarm_2017}, as well as gradient-free and data-driven approaches \cite{ActLocSwarm_Mani_2011,OptActNeural_KaliseRomeroMorrisZhong_2024}. For infinite-dimensional systems, optimal actuator location has been optimized using LQR, $\mathcal{H}_2$, and $\mathcal{H}_\infty$ objectives \cite{LQRActLoc_Morris_2011,H_2_ActLoc_KasinathanMorris_2013,H_Inf_ActLoc_KasinathanMorris_2013,LQRActDes_VestMorris_2023}. Other PDE approaches employ spectral and moment-based criteria \cite{SnsLoc_Heat_ZuaZua_2014,ActShape_ParaMoment_Zuazua_2017,ActLoc_Brunovsky_Zuazua_2022}, as well as shape and topology optimization for parabolic, wave, and structural models \cite{ShapeCalc_KaliseKuniscgSturm_2018,ActTopo_Wave_Munch_2009,EulerBernoulli_SajjadKaliseMorrisSturm_2022,ActShape_Bridge_Berntsson_2023,ActTopo_Beam_SokolowskiWyse_2026,ActTopo_DgnPara_Yang_2024}.
	
	By comparison, actuator-design theory for nonlinear systems remains sparse. In finite dimensions, controllability and observability functions were used in a Gramian-based placement criteria \cite{ActSnsLoc_FinNL_Gramian_Georges_1995}. In an infinite-dimensional setting, the existence results and necessary first-order conditions have been established for the joint actuator and control design for semilinear systems with a single fixed initial condition \cite{SemiLin_OptCond_SajjadMorris_2019}.
	
	Practical systems may encounter a range of initial conditions and therefore the  actuator design should perform well over all possible states. For the linear systems with a quadratic cost, the value function can be obtained by solving a Riccati equation. Letting  $\theta$ indicate the dependence on the actuator design, and $\Pi(t, \theta)$ the Riccati operator, the value function
	\begin{equation*}
		V(z_0,\theta)=\gen{z_0,\Pi(\theta)z_0}.
	\end{equation*}
	The worst-case value and initial conditions are characterized  by the largest eigenvalue of $\Pi(\theta)$ and its corresponding eigenspace, respectively \cite{CVXActLoc_Geromel_1989,LQRActLoc_Morris_2011}.
	Such a  calculation is not possible for nonlinear systems.
	
	The extension to worst-case nonlinear actuator design presents three main difficulties. The optimization is  a nested min--max--min problem that generally must be treated as a sequential game where the order of optimization cannot be interchanged, and so simultaneous descent--ascent methods may fail \cite{OptMinimax_JinNetrapalliJordan_2020}. A simple example is provided in the next section to illustrate this issue. Second, maximization over the initial condition can make the worst-case objective nonsmooth, even when the underlying cost function is, since the worst-case initial condition may switch or be nonunique.  No comparable characterization is available for semilinear systems, where evaluating the worst case requires repeated solutions of the nonlinear optimal-control problem and a generally nonconcave maximization over the initial condition.
	
	To the best of our knowledge, worst-case optimal actuator design has not previously been developed for nonlinear systems. This paper addresses this gap by formulating actuator design with respect to the worst-case initial condition. We address these difficulties by preserving the nested structure, establishing continuity and existence for the associated optimization problems. Non-differentiability is addressed by  obtaining nonsmooth Clarke optimality conditions for infinite-dimensional semilinear systems. These results lead a  algorithm  for the combined optimization problem that uses derivative information.
	
	The principal contributions of this paper are as follows:
	\begin{enumerate}
		\item We formulate worst-case actuator design for infinite-dimensional semilinear systems as a nested min--max--min problem, establish existence of optimal designs, and show that the optimization order cannot generally be interchanged.
		
		\item We derive adjoint-based Clarke optimality conditions for the worst-case initial condition and actuator design. The design portion of these conditions provide upper estimates when the optimal control is not unique but become tight under uniqueness.
		
		\item We develop a numerical method combining a multistart worst-case oracle with a quadratic BFGS bundle method and evaluate it on linear and nonlinear distributed-parameter systems.
	\end{enumerate}
	
	The  paper is organized as follows. \Cref{sec:setting} introduces the semilinear system and formulates the nested worst-case actuator-design problem. This problem need not admit a saddle point; this is illustrated with an example.  Thus, the optimization order must be preserved. \Cref{sec:optimality} states some background material on Clarke derivatives and states a nonsmooth Danskin-envelope result. This is used to obtain optimality conditions. \Cref{sec:algorithm} presents the worst-case oracle and bundle algorithm, and \cref{sec:numerics} reports  results of implementation of this algorithm on several examples.
	
	\section{Problem formulation}\label{sec:setting}
	
	We consider the semilinear control system
	\begin{subequations}\label{eq:dyn}
		\begin{align}
			& \dot{z}(t) = A z(t) + f(z(t)) + B(\theta)u(t), && t\in(0,t_f],\\
			& z(0)=z_0,
		\end{align}
	\end{subequations}
	where the state space $\Z$ is a real Hilbert space and $A:\D(A)\to\Z$ generates a $C_0$-semigroup $T(t)$. The nonlinearity $f:\Z\to\Z$ is continuously Fr\'echet differentiable with derivative $Df$ bounded on bounded sets. Hence, by the mean value theorem, $f$ is also locally Lipschitz on bounded sets. The initial condition $z_0$ is assumed to be in a compact and convex set $Z_0\subset\Z$.
	
	Let $\theta\in \K$ denote the design parameters, and let $K_{ad}\subset\K$ be the nonempty compact and convex set of admissible designs. Such a design may specify, for example, actuator centers, widths, or shape parameters after a finite dimensional discretization. For each $\theta\in K_{ad}$, the control-input operator $B(\theta)\in\LC(\U,\Z)$ maps the real separable Hilbert control space $\U$ into $\Z$. We assume the nonlinear dependence $B(\cdot):\K\to\LC(\U,\Z)$ is continuously Fr\'echet differentiable, and denote the derivative by $DB(\theta)\in \LC(\K,\LC(\U,\Z))$. This implies that $B$ is Lipschitz and bounded on $K_{ad}$, so there exist constants $L_B,K_B>0$ such that $\norm{B(\theta_1)-B(\theta_2)}_{\LC(\U,\Z)} \leq L_B\norm{\theta_1-\theta_2}_2$ and $\norm{B(\theta_1)}_{\LC(\U,\Z)} \leq K_B$ for all $\theta_1,\theta_2\in K_{ad}$.
	
	For some nonempty, closed, and convex set $\U_{ad}\subset\U ,$  the admissible control set is
	\begin{equation*}
		U_{ad} := \left\{ u\in L^2(0,t_f;\U) : u(t)\in\U_{ad} \text{ for a.e. } t\in[0,t_f] \right\},
	\end{equation*}
	Constraints on the control are incorporated into the definition of $\U_{ad}.$
	Since $\U_{ad}$ is closed and convex, so is $U_{ad}$ and thus it is weakly closed in $L^2(0,t_f;\U)$ \cite[Thm.~1.16]{OptPDE_HinzePinnauUlbrich_2009}.
	
	For some fixed $(z_0,u,\theta)\in\Z\times L^2(0,t_f;\U)\times\K$, a mild solution of \cref{eq:dyn} is a function $z\in C([0,t_f];\Z)$ satisfying
	\begin{equation}\label{eq:mild_sol}
		z(t) = T(t)z_0 + \int_0^t T(t-s)\left(f(z(s)) + B(\theta)u(s)\right),ds.
	\end{equation}
	For fixed data, the assumptions stated above ensure existence and uniqueness of mild solutions on some interval of existence; see \cite{SemiLin_OptCond_SajjadMorris_2019} or \cite[Thm.~5.5.1] {InfDimOptCtr_Fattorini_1999}. We assume that such a mild solution exists for all admissible $(z_0,u,\theta)$ on the interval $[0,t_f]$, together with uniform bounds on the state trajectory on bounded sets of data. These requirements are imposed on an open neighbourhood of $Z_0\times U_{ad}\times K_{ad}$, so that the solution map and cost functional remain defined under small perturbations outside the admissible set. This is later required to compute Clarke derivatives on boundary points of the admissible set.
	
	Throughout, we write $\norm{y}_\infty := \sup_{t\in[0,t_f]}\norm{y(t)}_\Z$ for the norm of $v\in C([0,t_f];\Z)$.
	
	\begin{assumption}[Well-posed dynamics]\label{as:sol}
		There exists an open neighbourhood $\mathcal N \subset \Z \times L^2(0,t_f;\U) \times \K$ of $Z_0\times U_{ad}\times K_{ad}$ such that, for every $(z_0,u,\theta)\in\mathcal N$, \cref{eq:dyn} admits a unqiue mild solution $z(\cdot; z_0,u,\theta)\in C([0,t_f];\Z)$. Moreover, for every $\delta>0$, there exists a constant $K_z(\delta)>0$ such that
		\begin{equation*}
			\norm{z(z_0,u,\theta)}_\infty \leq K_z(\delta),
		\end{equation*}
		for all $(z_0,u,\theta)\in\mathcal N$ satisfying $\norm{u}_{L^2(0,t_f;\U)} \le \delta$.
	\end{assumption}
	
	Consider the cost functional $J: Z_0 \times L^2 ([0,t_f];\U) \times \K \to \R$ defined by
	\begin{equation}\label{eq:cost}
		J(z_0,u,\theta) := \int_0^{t_f}\ell(z(t;z_0,u,\theta)+r( u(t))\, dt + F(\theta),
	\end{equation}
	where $z(\cdot;z_0,u,\theta)$ is the mild solution, and $\ell:\Z\to\R$, $r:\U\to\R$ and $F:\K\to\R$ are continuously Fr\'echet differentiable. Since $\Z$, $\U$, $\R^d$ are Hilbert spaces, for each $z,u,\theta$ there exists $\nabla \ell(z) \in \Z$, $\nabla r(u) \in \U $ and $\nabla F (\theta)\in\K$ so that
	\begin{equation*}
		D\ell (z) [h_z] = \gen{\nabla \ell(z), h_z}, \quad
		Dr (u) [h_u] = \gen{\nabla r(u), h_u}, \quad
		D F (\theta)[h_\theta] = \gen{\nabla F (\theta), h_\theta}.
	\end{equation*}
	
	\begin{assumption}[Cost]\label{as:cost}
		The functions $\ell$ and $r$ satisfy the following.
		\begin{enumerate}[label=\textup{(\alph*)},leftmargin=*]
			\item
			$\ell$ is bounded below, and its gradient $\nabla\ell$ is bounded on bounded sets;
			
			\item
			$r$ is convex and there are constants $a,c_r>0$ such that $a\norm{u}_{\U}^2\le r(u)\le c_r\left(1+\norm{u}_{\U}^2\right)$ for all $u\in\U$.
		\end{enumerate}
	\end{assumption}
	
	\Cref{as:cost} holds, for example, for the quadratic cost $\ell(z)=\gen{Qz,z}_{\Z}$ and $r(u)=\gen{Ru,u}_{\U}$, where $Q$ is bounded, self-adjoint, and positive semidefinite and $R$ is bounded, self-adjoint, and coercive.
	
	The problem is to find an actuator design and admissible control that minimizes the cost over all initial conditions $z(0) \in Z_0$. For a fixed design and initial state, let $V$ denote the value function, and let $W$ denote the worst value over the admissible initial states; that is,
	\begin{equation*}
		V(z_0,\theta)=\inf_{u\in U_{ad}}J(z_0,u,\theta),\qquad W(\theta)=\sup_{z_0\in Z_0}V(z_0,\theta).
	\end{equation*}
	We seek the actuator design that minimizes this worst-case cost:
	\begin{equation}\label{pb:optAct_wc}
		\inf_{\theta\in K_{ad}}W(\theta) = \inf_{\theta\in K_{ad}}\sup_{z_0\in Z_0} V(z_0, \theta).
	\end{equation}
	
	The minimax inequality
	\begin{equation}
		\inf_{\theta\in K_{ad}}\sup_{z_0\in Z_0}V(z_0,\theta) \ge \sup_{z_0\in Z_0}\inf_{\theta\in K_{ad}}V(z_0,\theta)
		\label{eq:minimax}
	\end{equation}
	holds in general, so this formulation yields a conservative prediction of cost. A pair $(\theta^\circ,z_0^\circ)\in K_{ad}\times Z_0$ is a \emph{saddle point} if
	\begin{equation}\label{eq:saddle}
		V(z_0,\theta^\circ) \leq V(z_0^\circ,\theta^\circ) \leq V(z_0^\circ,\theta),
		\qquad \forall \, (\theta,z_0)\in K_{ad}\times Z_0
	\end{equation}
	and so \eqref{eq:minimax} holds with equality, allowing the optimization order to be interchanged.
	
	The following linear example shows that a saddle point need not exist, even with a single actuator-design variable.
	From a game-theoretic perspective, this means the problem is sequential rather than simultaneous. In the absence of a saddle point, these two formulations are not equivalent. Consequently, gradient descent--ascent (GDA) methods that update the minimizing and maximizing variables simultaneously are not guaranteed to converge to a meaningful solution and may instead oscillate; in addition to the following example,  see \cite{OptMinimax_JinNetrapalliJordan_2020}.
	
\begin{figure}[t]
		\centering
		\subfloat[Value functions.]{\label{fig:saddle_cost}\includegraphics[width=0.32\textwidth]{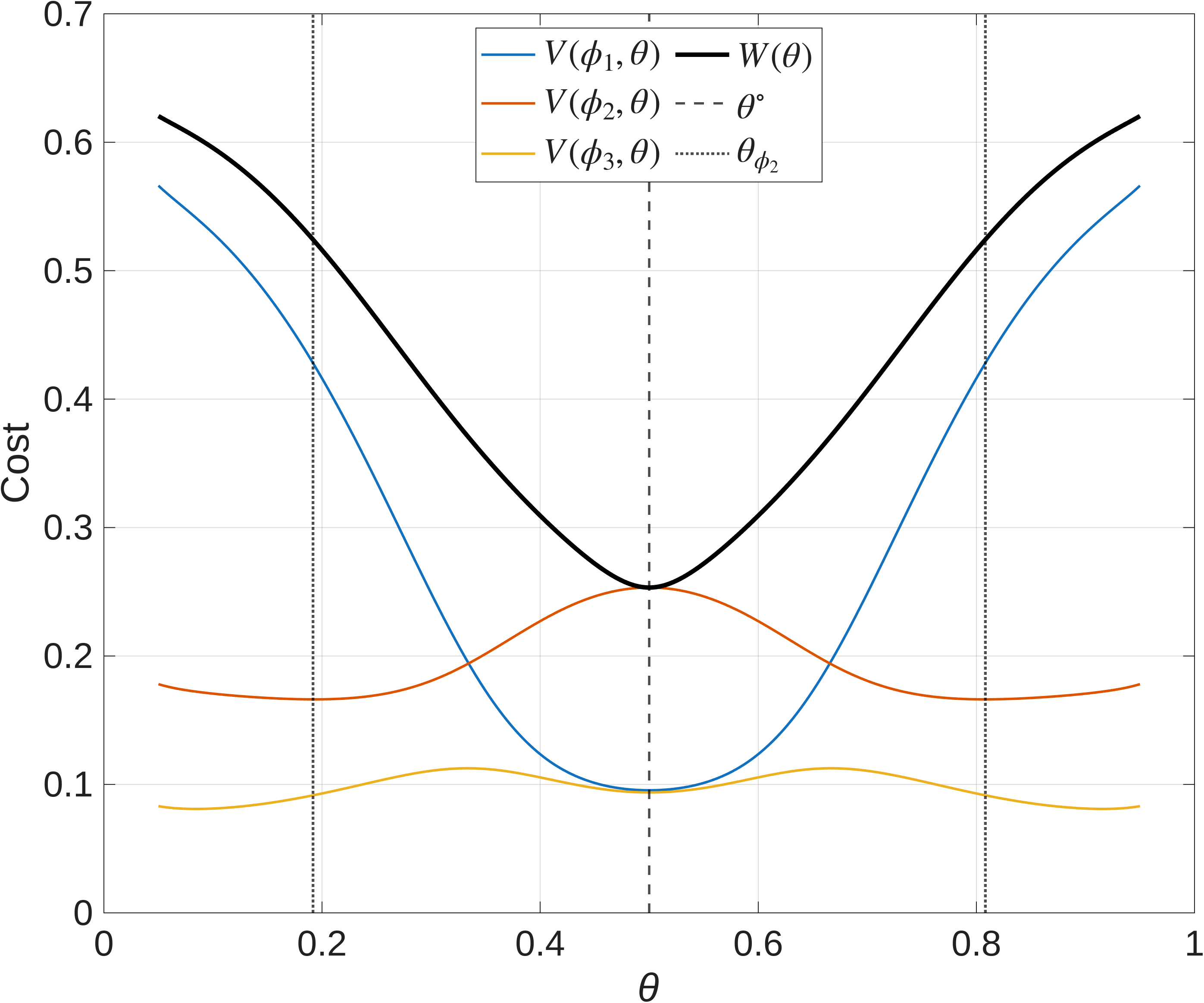}}\hfill
		\subfloat[GDA design iterates: location vs iteration.]{\label{fig:GDA_fail_design}\includegraphics[width=0.32\textwidth]{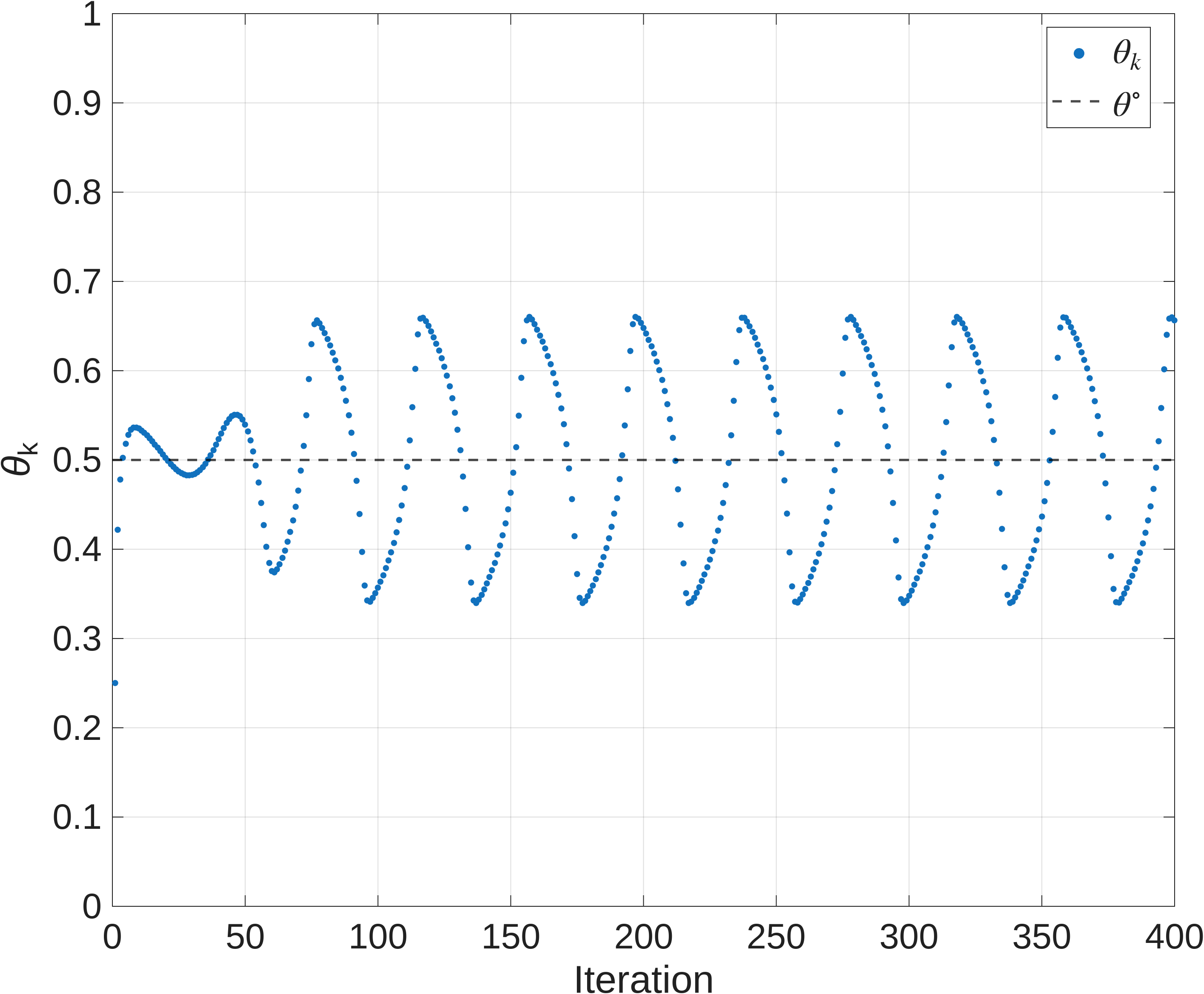}}\hfill
		\subfloat[Energy in each mode vs iteration.]{\label{fig:GDA_fail_IC}\includegraphics[width=0.32\textwidth]{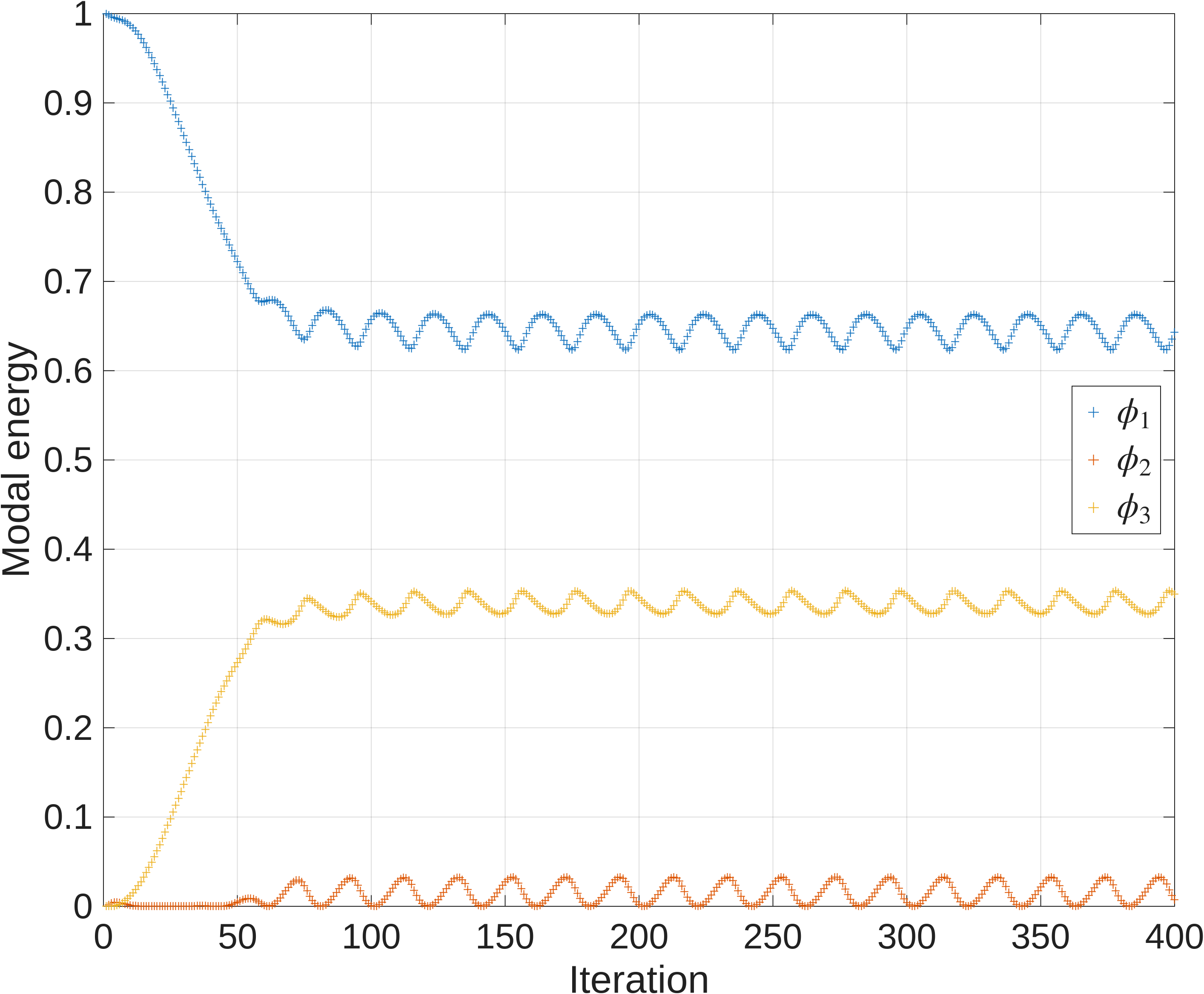}}
		\caption{Three-mode heat example. (a) The best actuator location to minimize the worst initial condition,  $\theta^\circ=0.5,$ does not minimize $V(\phi_2,\theta)$. (b)--(c) Descent--ascent algorithm (step sizes $0.1$) produces persistent oscillations in the location and initial-states.}
		\label{fig:heat-gda}
	\end{figure}

	\begin{example} \label{ex:heat_noSaddle}
		Consider the heat equation
		\begin{equation*}
			\partial_t z = \nu\partial_{xx} z + b(x;\theta)u(t), \qquad x\in(0,1),
		\end{equation*}
		with homogeneous Dirichlet boundary conditions, where $\nu=0.05$ and
		\begin{equation*}
			b(x;\theta) = \frac{1}{\sqrt{2\pi}\sigma} \exp\left(-\frac{(x-\theta)^2}{2\sigma^2}\right),
		\end{equation*}
		with $\sigma=0.04$. We take $K_{ad}=[0.05,0.95]$, $Z_0=\{ z\in L^2(0,1) : \norm{z} \le 1\}$, and $t_f=5$, with the quadratic costs $\ell(z)=\norm{z}^2$ and $r(u)=10^{-3}|u|^2$, no design penalty, and unconstrained controls. The equation is discretized using the first $N_s=3$ normalized sine modes $\phi_n(x)=\sqrt{2}\sin(n\pi x)$, for $n=1,\dots,N_s$. In modal coordinates this is a finite-horizon LQR problem,
		\begin{equation*}
			\dot z = Az + B(\theta)u, \qquad J(z_0,u,\theta) = \int_0^{t_f} z(t)^\top Q z(t) + R\,u(t)^2 \,dt,
		\end{equation*}
		with $Q=I_3$, $R=10^{-3}$, initial conditions in the unit ball of $\R^3$, and
		\begin{equation*}
			A=-\nu\pi^2
			\begin{pmatrix}
				1&0&0\\
				0&4&0\\
				0&0&9
			\end{pmatrix},
			\qquad
			B(\theta) = \sqrt{2}
			\begin{pmatrix}
				e^{-\frac12\sigma^2\pi^2}\sin(\pi\theta)\\
				e^{-2\sigma^2\pi^2}\sin(2\pi\theta)\\
				e^{-\frac92\sigma^2\pi^2}\sin(3\pi\theta)
			\end{pmatrix}.
		\end{equation*}
		For each $\theta$, the optimal control is the linear feedback $u^\circ(t)=-R^{-1}B(\theta)^\top\Pi(t;\theta)z(t)$, where $\Pi(\cdot;\theta)$ solves the differential Riccati equation
		\begin{equation*}
			-\dot\Pi = A^\top\Pi + \Pi A - \Pi B(\theta)R^{-1}B(\theta)^\top\Pi + Q, \qquad \Pi(t_f;\theta)=0.
		\end{equation*}
		The parameterized value function is therefore the quadratic form $V(z_0,\theta)=z_0^\top\Pi(0;\theta)z_0$. Since $\Pi(0;\theta)$ is symmetric and positive semidefinite, maximizing over the unit ball gives
		\begin{equation*}
			W(\theta) = \max_{\norm{z_0}\le1} z_0^\top \Pi(0;\theta)z_0 = \lambda_{\max}\left(\Pi(0;\theta)\right),
		\end{equation*}
		and the worst-case initial conditions are the unit eigenvectors associated with $\lambda_{\max}$.
		
		As shown in Figure~\ref{fig:heat-gda}\subref{fig:saddle_cost}, the worst-case optimal design is $\theta^\circ=0.5$, for which the worst-case initial condition is the second heat mode $\phi_2$. At this design the actuator sits at the node of $\phi_2$, so the second entry of $B(\theta^\circ)$ vanishes and the second mode is uncontrollable. For $(\phi_2, \theta^\circ)$ to be a saddle point, the second inequality in \cref{eq:saddle} would require $V(\phi_2, \theta^\circ) \le V(\phi_2,\theta)$ for all $\theta \in K_{ad}$. However, this condition fails, since moving the actuator away from the center makes the second mode controllable and strictly decreases the cost associated with $\phi_2$. In particular, $V(\phi_2,\cdot)$ is minimized at $\theta_{\phi_2} \approx 0.192$ and $0.808$, so $V(\phi_2, \theta_{\phi_2}) < V(\phi_2, \theta^\circ)$. Hence $(\phi_2, \theta^\circ)$ is not a saddle point, despite solving the worst-case optimal actuator problem.
		
		The resulting oscillatory behaviour of simultaneous GDA applied to $V$, using step sizes $\eta_\theta=\eta_{z_0}=0.1$, is shown in Figure~\ref{fig:heat-gda}\subref{fig:GDA_fail_design} and~\subref{fig:GDA_fail_IC}. Smaller step sizes, on the order of $10^{-3}$, produced the same behaviour, but the oscillations evolved more slowly and required more iterations to observe.
		\hfill$\triangleleft$
	\end{example}
	
	\section{Optimality conditions} \label{sec:optimality}
	
	We first establish existence at each level of the nested problem and regularity of the value functions. In addition to the standing hypotheses, we impose the following state-continuity assumption, primarily to establish continuity of the adjoints and in the later optimality analysis. We also use it to  prove existence of optimal controls, which avoids making additional assumptions on the nonlinearity.
	
	\begin{assumption}[State-map continuity]\label{as:state_continuity}
		If $(z_{0,n},\theta_n)\to(z_0,\theta)$ strongly in $Z_0\times K_{ad}$ and $u_n\weakto u$ weakly in $L^2(0,t_f;\U)$, then
		\begin{equation*}
			z(z_{0,n},u_n,\theta_n)\to z(z_0,u,\theta) \quad\text{in }L^2(0,t_f;\Z).
		\end{equation*}
	\end{assumption}
	
	The following proposition shows that this assumption holds for several relevant classes of systems.
	
	\begin{proposition}[Sufficient conditions for state-map continuity]\label{pp:state_continuity}
		\Cref{as:state_continuity} holds if either
		\begin{enumerate}[label=\textup{(\alph*)},leftmargin=*]
			\item $B(\theta):\U\to\Z$ is a compact  operator for every $\theta\in K_{ad}$;
			\item $T(t):\Z\to\Z$ is a compact operator for every $t>0$.
		\end{enumerate}
		Furthermore, under either assumption,  the state trajectories  converge in $C([0,t_f];\Z)$.
	\end{proposition}
	\begin{proof}
		(a) Fix a design $\theta\in K_{ad}$ and define the linear operator $\mathcal B_\theta : L^2(0,t_f;\U)\to C([0, t_f];\Z)$ by
		\begin{equation*}
			(\mathcal B_\theta v)(t)=\int_0^t T(t-s)B(\theta)v(s)\,ds.
		\end{equation*}
		
		
		Under condition~(a), $T(t)B(\theta)$ is a compact operator  and is also has norm that is continuous in $t$, so the compactness argument in the proof of \cite[Thm.~5.5.19(b)]{InfDimOptCtr_Fattorini_1999} applies to this kernel and yields compactness of $\mathcal B_\theta:L^2(0,t_f;\U)\to C([0,t_f];\Z)$.
		
		With condition~(b), setting p=2 in \cite[Thm.~5.5.21(a)]{InfDimOptCtr_Fattorini_1999},  gives the  conclusion by composition with the bounded map $v\mapsto B(\theta)v$.
		
		To complete the argument, take  sequences as in \cref{as:state_continuity}, and write $z_n=z(\cdot;z_{0,n},u_n,\theta_n)$ and $z=z(\cdot;z_0,u,\theta)$. Compactness of $\mathcal B_\theta$ implies $\mathcal B_\theta(u_n-u)\to0$ in $C([0,t_f];\Z)$. Let $M=\sup_{0\le t\le t_f}\norm{T(t)}$. Since the solution map is assumed to be bounded on bounded control sets, we can place the state trajectories in a common state ball. Let $L_f$ be a Lipschitz constant for $f$ on this common bounded state ball. Subtracting the mild equations and applying Gr\"onwall's inequality yields
		\begin{multline*}
			\norm{z_n-z}_\infty \le e^{ML_ft_f}\Bigl(M\norm{z_{0,n}-z_0}_\Z + \norm{\mathcal B_\theta(u_n-u)}_\infty \\
			+ M\sqrt{t_f}\norm{B(\theta_n)-B(\theta)}\norm{u_n}_{L^2}\Bigr)\to0.
		\end{multline*}
		The last term tends to zero by continuity of $B$ and boundedness of the control sequence.
	\end{proof}
	
	In particular, condition~(a) holds whenever $\U$ is finite-dimensional, since then $B(\theta)$ is bounded with  finite rank. This covers the finitely many actuator inputs used in the numerical examples below, without requiring a compact semigroup. Condition~(b) also covers systems with compact parabolic semigroups, which includes systems of ordinary differential equations.
	
	The adjoint state $p(z_0,u,\theta)$ is the unique mild solution of
	\begin{subequations}\label{eq:adjt}
		\begin{align}
			\dot{p}(t) &= -\left[A + D f(z(t))\right]^*p(t) - \nabla \ell(z(t)), && t\in[0,t_f),\\
			p(t_f) &= 0,
		\end{align}
	\end{subequations}
	for state trajectory $z=z(\cdot;z_0,u,\theta)$. The adjoint variable provides gradient formulas for all three derivatives off the cost $J$; see e.g.~\cite[Ch.~6]{InfDimOptCtr_Fattorini_1999} and \cite{SemiLin_OptCond_SajjadMorris_2019}.
	
	Let $\{e_1,\dots,e_d\}$ be the standard basis of $\R^d$ and recall $DB(\theta)\in\LC(\K,\LC(\U,\Z))$ is the Fr\'echet derivative of $B$ at $\theta$. For each $i=1,\dots,d$, define
	\begin{equation*}
		D_{\theta_i}B(\theta):=DB(\theta)[e_i].
	\end{equation*}
	
	\begin{lemma}[Properties of the cost functional]\label{lm:reduced_cost}
		Let \cref{as:sol,as:cost,as:state_continuity} hold. Then $J$ is well defined on $Z_0\times U_{ad}\times K_{ad}$ and has the following properties.
		\begin{enumerate}[label=\textup{(\alph*)},leftmargin=*]
			\item \textup{(Coercivity)}
			There are constants $a,c\in\R$ such that
			\begin{equation*}
				J(z_0,u,\theta) \ge a\norm{u}_{L^2(0,t_f;\U)}^2 + c,
			\end{equation*}
			for all $(z_0,u,\theta)\in Z_0\times U_{ad}\times K_{ad}$.
			
			\item \textup{(Lower semicontinuity)}
			If $(z_{0,n},\theta_n)\to(z_0,\theta)$ strongly and $u_n\weakto u$ weakly in $L^2(0,t_f;\U)$, as in \cref{as:state_continuity}, then
			\begin{equation*}
				J(z_0,u,\theta) \le\liminf_{n\to\infty} J(z_{0,n},u_n,\theta_n).
			\end{equation*}
			
			\item \textup{(Differentiability)}
			$J$ is Fr\'echet differentiable on $Z_0\times U_{ad}\times K_{ad}$. Writing $z=z(\cdot;z_0,u,\theta)$ and $p$ for the corresponding adjoint state, its derivatives and gradient are
			\begin{align*}
				\nabla_u J(z_0,u,\theta) &= \nabla r(u(\cdot)) + B(\theta)^*p(\cdot),\\
				D_uJ(z_0,u,\theta)[h_u] &= \int_0^{t_f} \gen{\nabla r(u(t)) + B(\theta)^*p(t), h_u(t)}_\U\,dt, \quad h_u\in L^2(0,t_f;\U),\\
				\nabla_{z_0}J(z_0,u,\theta) &= p(0),  \\
				D_{z_0} J(z_0,u,\theta)[h_0] &= \gen{p(0), h_{0}}_\Z, \quad h_0\in\Z,\\
				[\nabla_\theta J(z_0,u,\theta)]_i &= \left[\nabla_{\theta}F(\theta)\right]_i + \int_0^{t_f} \gen{p(t),D_{\theta_i}B(\theta)u(t)}_{\Z} \,dt, \quad i=1,\dots,d,\\
				D_\theta J(z_0, u, \theta)[h_\theta] & = \gen{\nabla F(\theta), h_\theta}_{\K} \\
				&\quad + \int_0^{t_f} \gen{p(t), D_\theta B(\theta)[h_\theta] u(t)}_\Z \,dt, \quad h_\theta\in\K.
			\end{align*}
			
		\end{enumerate}
	\end{lemma}
	\begin{proof}
		For $(z_0,u,\theta)\in Z_0\times U_{ad}\times K_{ad}$, the function $t\mapsto\ell(z(t;z_0,u,\theta))$ is continuous, and $0\le r(u(\cdot))\le c_r\bigl(1+\norm{u(\cdot)}_{\U}^2\bigr)$ is integrable by \cref{as:cost}(b). Hence $J$ is well defined.
		
		(a) By \cref{as:cost}, $J(z_0,u,\theta)\ge a\norm{u}_{L^2}^2 + t_f\inf_{z\in\Z}\ell(z) + \min_{\theta\in K_{ad}}F(\theta)$.
		
		(b) Let $z_n$ and $z$ be the corresponding state trajectories. Since $u_n$ is bounded, \cref{as:sol} places these trajectories in a common ball, on which $\ell$ has Lipschitz constant $L_\ell>0$, so
		\begin{equation*}
			\left| \int_0^{t_f} \ell(z_n(t)) - \ell(z(t))\,dt \right| \le L_\ell \norm{z_n-z}_{L^2}\to 0,
		\end{equation*}
		by \cref{as:state_continuity}. The functional $u\mapsto\int_0^{t_f}r(u(t))\,dt$ is convex and continuous on $L^2(0,t_f;\U)$, hence weakly sequentially lower semicontinuous \cite[Thm.~1.18]{OptPDE_HinzePinnauUlbrich_2009}, and $F$ is continuous.
		
		(c) The differentiability of $J$ with respect to $u$ is standard. Since $f$ and $B$ are continuously differentiable, the state map $(z_0,u,\theta)\mapsto z(\cdot;z_0,u,\theta)$ is Fr\'echet differentiable from $\mathcal N$ into $C([0,t_f];\Z)$; see \cite[Sec.~1.4.2 and~1.6]{OptPDE_HinzePinnauUlbrich_2009}, and \cite{SemiLin_OptCond_SajjadMorris_2019}.
		
		Since $r$ is convex and differentiable, the supporting hyperplane inequality \cite[Prop.~17.7]{cxvMonotonOperator_BauschkeCombettes_2010} holds
		\begin{equation*}
			r(u+\alpha v) \ge r(u) + \alpha\gen{\nabla r(u), v}_\U, \qquad u,v\in\U,\quad \alpha>0.
		\end{equation*}
		For $\nabla r(u)\ne 0$, choose $v=\nabla r(u)/\norm{\nabla r(u)}_\U$ and $\alpha=(1+\norm{u}_\U^2)^{-1/2}$. By \cref{as:cost}(b), $r(u)\ge 0$ which implies that, for some $c>0$, $\norm{\nabla r(u)}_\U \le c ( 1 + \norm{u}_\U^2)^{1/2}$. Moreover, this implies
		\begin{equation*}
			\norm{\nabla r(u(t))}_{L^2(0,t_f;\U)}^2\,dt  \leq c^2 \left( t_f + \norm{u}_{L^2(0,t_f;\U)}^2 \right).
		\end{equation*}
		Hence the integral functional $u\mapsto\int_0^{t_f}r(u(t))\,dt$ is Fr\'echet differentiable, with derivative $h_u\mapsto\int_0^{t_f}\gen{\nabla r(u(t)),h_u(t)}_{\U}\,dt$.
		
		Since $\ell$ and $F$ are continuously differentiable, the chain rule for Fr\'echet derivatives \cite[Pg.~50]{OptPDE_HinzePinnauUlbrich_2009} and adjoint calculations give the above derivativevs, see, e.g.,~\cite[Ch.~6]{InfDimOptCtr_Fattorini_1999} and \cite{SemiLin_OptCond_SajjadMorris_2019}. We identify the gradient $\nabla_\theta J $ by noting $DB(\theta)[h_\theta]=\sum_{i=1}^d \left[h_{\theta}\right]_i D_{\theta_i}B(\theta)$.
	\end{proof}
	
	\begin{lemma}\label{lm:sensitivity_continuity}
		Assume parts~(a), and (c) of \cref{as:cost}, and \cref{as:state_continuity}. If $(z_{0,n},\theta_n)\to(z_0,\theta)$ strongly in $Z_0\times K_{ad}$ and $u_n\weakto u$ weakly in $L^2(0,t_f;\U)$, with $u_n,u\in U_{ad}$, then letting $p_n, p$ indicate the corresponding solutions to the adjoint equation \eqref{eq:adjt}
		\begin{align}
			p_n &\to p && \text{strongly in }C([0,t_f];\Z), \label{eq:adjoint_continuity}   \\
			\nabla_{z_0}J(z_{0,n},u_n,\theta_n) &\to \nabla_{z_0}J(z_0,u,\theta),  && \text{strongly in }\Z,\label{eq:initial_gradient_continuity}\\
			\nabla_\theta J(z_{0,n},u_n,\theta_n) & \to \nabla_\theta J(z_0,u,\theta), && \text{strongly in } \K.
			\label{eq:design_gradient_continuity}
		\end{align}
	\end{lemma}
	\begin{proof}
		Let $z_n$ and $z$ be the corresponding state trajectories. Since $u_n$ is weakly convergent and hence bounded, \cref{as:sol} gives a ball in $\Z$ containing all $z_n$ and $z$. Since $Df$ and $\nabla\ell$ are bounded on bounded sets, let $L_f$ and $L_\ell$ be bounds for them on this ball. Let $M:=\sup_{t\in[0,t_f]}\norm{T(t)}_{\LC(\Z)}$. Subtracting the mild adjoint equations and applying Gr\"onwall's inequality implies
		\begin{multline*}
			\norm{p_n-p}_\infty \le Me^{ML_ft_f}\int_0^{t_f}\Bigl( \norm{p}_\infty\norm{Df(z_n(t))-Df(z(t))}_{\LC(\Z)} \\
			+\norm{\nabla\ell(z_n(t))-\nabla\ell(z(t))}_\Z \Bigr)\,dt.
		\end{multline*}
		By \Cref{as:state_continuity}, $z_n\to z$ strongly in $L^2(0,t_f;\Z)$. Every subsequence therefore has a further subsequence converging to $z(t)$ for a.e~$t\in[0,t_f]$. Along this further subsequence, continuity of $Df$ in the operator norm of $\LC(\Z)$ and continuity of $\nabla\ell$ in the norm of $\Z$ imply $Df(z_n(t))\to Df(z(t))$ in $\LC(\Z)$ and $\nabla\ell(z_n(t))\to\nabla\ell(z(t))$ in $\Z$ for a.e~$t\in[0,t_f]$. Moreover, their respective differences are bounded by $2L_f$ and $2L_\ell$, so the dominated convergence theorem gives strong convergence in $L^1(0,t_f;\LC(\Z))$ and $L^1(0,t_f;\Z)$. Thus the integral above tends to zero and $p_n\to p$ in $C([0,t_f];\Z)$. This proves \cref{eq:adjoint_continuity}. Since $\nabla_{z_0}J(z_0,u,\theta)=p(0)$, it also proves \cref{eq:initial_gradient_continuity}.
		
		For the design derivative, fix $i\in\{1,\ldots,d\}$ and define $\psi_{n,i}:=D_{\theta_i}B(\theta_n)^*p_n\in L^2(0,t_f;\U)$ and $\psi_i:=D_{\theta_i}B(\theta)^*p\in L^2(0,t_f;\U)$. Then continuity of $DB(\cdot)$ under the operator norm of $\LC(\K,\LC(\U,\Z))$ gives
		\begin{align*}
			\norm{\psi_{n,i} - \psi_i}_{L^2} &\le \norm{D_{\theta_i} B(\theta_n)}_{\LC(\U,\Z)} \norm{p_n - p}_{L^2} \\
			&\quad + \norm{D_{\theta_i} B(\theta_n) - D_{\theta_i}B(\theta)}_{\LC(\U,\Z)}\norm{p}_{L^2} \to 0.
		\end{align*}
		So  $\psi_{n,i}\to\psi_i$ in $L^2(0,t_f;\U)$. Next, using the adjoint formula
		\begin{align*}
			&|[\nabla_\theta J(z_{0,n},u_n,\theta_n)-\nabla_\theta J(z_0,u,\theta)]_i| \\
			&\qquad \le |\left[\nabla_{\theta} F(\theta_n) - \nabla_{\theta} F(\theta) \right]_i| + \norm{\psi_{n,i}-\psi_i}_{L^2}\norm{u_n}_{L^2} +|\gen{\psi_i,u_n-u}_{L^2}|\to 0.
		\end{align*}
		The first term tends to zero because $F$ is continuously differentiable. The second tends to zero because $\psi_{n,i}\to\psi_i$ strongly in $L^2(0,t_f;\U)$ and and the sequence $u_n$ is bounded in $L^2(0,t_f;\U)$. The last tends to zero by weak convergence of $u_n$ in $L^2(0,t_f;\U)$. Thus each of the $d$ design gradient components converge, proving \cref{eq:design_gradient_continuity}.
	\end{proof}
	
	Lipschitz continuity of the value function with respect to initial condition, on an infinite-dimensional state space and a globally Lipshitz nonlinearity has been shown \cite[Thm.~6.2.2]{InfOptCtrl_LiYong_1995}. Local Lipschitz continuity holds, jointly in the initial state and design,  under our assumptions, in particular local Lipshitz continuity of the nonlinearity.  Furthermore, standard arguments using the compactness of $Z_0$ and $K_{ad}$ imply the existence of a worst-case initial state and optimal design. A uniform bound on all optimal controllers over all $(z_0,\theta)\in Z_0\times K_{ad}$, is also obtained, which is  used later. For completeness, proofs are in the following theorem.
	
	\begin{proposition}[Existence and continuity]\label{pp:existence}
		Under \cref{as:sol,as:cost,as:state_continuity}, the following hold.
		\begin{enumerate}[label=\textup{(\alph*)},leftmargin=*]
			\item
			For every $(z_0,\theta)\in Z_0\times K_{ad}$, there is an optimal controller $u^\circ\in U_{ad}$. Moreover, there exists $\delta>0$ such that
			\begin{equation*}
				\overline U_{ad} := \{u\in U_{ad} : \norm{u}_{L^2}\le\delta\},
			\end{equation*}
			satisfies
			\begin{equation*}
				V(z_0,\theta) = \min_{u\in\overline U_{ad}}J(z_0,u,\theta),
			\end{equation*}
			for every $(z_0,\theta)\in Z_0\times K_{ad}.$
			
			\item
			$V$ is  Lipschitz  continuous  on $Z_0\times K_{ad}$ and $W$ is Lipschitz continuous on $K_{ad}$.
			
			\item
			For every $\theta\in K_{ad}$, there is a $z_0^\circ\in Z_0$ such that $W(\theta) = V(z_0^\circ,\theta)$, and \cref{pb:optAct_wc} admits an optimal design.
		\end{enumerate}
	\end{proposition}
	\begin{proof}
		(a)
		Existence follows by the direct method. By \Cref{lm:reduced_cost}(i)--(ii), $J(z_0,\cdot,\theta)$ is coercive and weakly sequentially lower semicontinuous. A minimizing sequence is therefore bounded and, by reflexivity of $L^2(0,t_f;\U)$, admits a weakly convergent subsequence. Its limit belongs to $U_{ad}$ by weak closedness and attains the minimum by lower semicontinuity; see, e.g.,~\cite{OptPDE_HinzePinnauUlbrich_2009, NonLin_OptCond_SajjadMorris_2019}.
		
		Now, choose any $\bar u\in U_{ad}$. Since $J(\cdot,\bar u,\cdot)$ is continuous and $Z_0\times K_{ad}$ is compact, $M_0 := \max_{Z_0\times K_{ad}} J(z_0,\bar u,\theta)$ is finite. For every optimal control $u^\circ$, coercivity and optimality imply
		\begin{equation*}
			a\norm{u^\circ}_{L^2}^2 - c \le J(z_0,u^\circ,\theta) \le J(z_0,\bar u,\theta) \le M_0.
		\end{equation*}
		Hence $\overline U_{ad}$ with $\delta:=\sqrt{(M_0+c)/a}$ contains all optimal controls.
		
		(b)
		By \Cref{lm:sensitivity_continuity}, the gradients $\nabla_{z_0}J$ and $\nabla_\theta J$ are sequentially continuous on $Z_0\times\overline U_{ad}\times K_{ad}$ with respect to strong convergence of $(z_0,\theta)$ and weak convergence of $u$. Since $Z_0\times K_{ad}$ is compact and $\overline U_{ad}$ is weakly sequentially compact, both gradients are bounded on this set. Let $L_J>0$ be such a bound. Since $Z_0\times K_{ad}$ is convex, the mean value theorem gives
		\begin{equation*}
			|J(z_{0,1},u,\theta_1)-J(z_{0,2},u,\theta_2)| \le L_J\left( \norm{z_{0,1}-z_{0,2}}_{\Z} + \norm{\theta_1-\theta_2}_2 \right)
		\end{equation*}
		for all $(z_{0,1},\theta_1),(z_{0,2},\theta_2)\in Z_0\times K_{ad}$ and $u\in\overline U_{ad}$. By part~(a), $V$ is a minimum of $J(\cdot,u,\cdot)$ over $\overline U_{ad}$, and $W$ is the supremum of $V(z_0,\cdot)$ over $Z_0$, so both are Lipschitz with the same constant.
		
		(c)
		Since $V$ is continuous, compactness of $Z_0$ gives attainment of the worst-case initial state, and continuity of $W$ along with compactness of  $K_{ad}$ yields attainment of the optimal design.
	\end{proof}
	
	In general, the value function $V$ is not classically differentiable. Even if $V$ is differentiable, the maximization over initial conditions can make $W$ nonsmooth. We therefore  treat \cref{pb:optAct_wc} directly as a nonsmooth optimization problem using Clarke directional derivatives.
	
	For a locally Lipschitz functional $F$ on a Hilbert space $\X$, let $d^cF(x;h)$ and $\partial^c F(x)$ denote its Clarke generalized directional derivative and subdifferential, respectively, so that
	\begin{equation*}
		d^cF(x;h) = \max_{\xi\in\partial^c F(x)}\gen{\xi,h}_\X.
	\end{equation*}
	We say $F$ is \emph{Clarke regular} when its directional derivative $dF$ exists and agrees with the Clark directional derivative $d^cF=dF$. Subscripts indicate partial generalized derivatives. If $X$ is nonempty and closed, any local minimizer $x^\circ$ of $F$ over $X$ satisfies
	\begin{equation*}
		0\in\partial^c F(x^\circ)+N_X(x^\circ),
		\qquad
		N_X(x):=\{\xi:\gen{\xi,y-x}_\X \le 0,\ \forall y\in X\}.
	\end{equation*}
	Precise definitions and the Clarke stationary condition are given in Appendix~\ref{app:clarke-background}. For background on generalized gradients, see \cite[Ch.~10]{Clarke_2013}.
	
	To differentiate the upper and lower envelopes defining the value functions,  we use Clarke's extension of Danskin's theorem to nonsmooth families \cite[Thm.~2.8.2]{Clarke_1990}, restated for minima. Directional derivative formulas were developed in finite dimensions by Danskin~\cite{Danskin_1967} and extended to infinite-dimensional spaces by Bernhard and Rapaport~\cite{Danskin_BernhardRapaport_1995}.
	
	\begin{theorem}[Danskin's formula] \label{thm:danskin}
		Let $X$ be an open subset of a real Hilbert space $\X$, let $U$ be a nonempty compact metric space, and let $J:X\times U\to\R$. Assume that $J(x,\cdot)$ is lower semicontinuous and bounded for every $x\in X$. Define
		\begin{equation*}
			V(x) = \min_{u\in U}J(x,u), \qquad U(x) = \argmin_{u\in U}J(x,u).
		\end{equation*}
		\begin{enumerate}[label=\textup{(\alph*)},leftmargin=*]
			\item
			If $J(\cdot, u)$ is uniformly locally Lipschitz, i.e.~there is some $L_J>0$ such that $\left| J(x_1,u) - J(x_2,u) \right| \leq L_J \norm{x_1 -x_2}_\X$. If also $\partial_x^c J$ has a closed graph in the sense that: if $x_i\to x$, $u_i\to u$ strongly, and $\xi_i\weakto\xi$ weakly with $\xi_i\in \partial^c J(x_i, u_i)$ then  $\xi \in \partial^cJ(x,u)$. Then $V$ is Clarke differentiable and, for every $x\in X$ and $h\in\X$,
			\begin{equation*}
				\partial^c V(x) \subset \overline{\co}\bigcup_{u\in U(x)}\partial_x^c J(x,u), \qquad d^cV(x;h) \le \max_{u\in U(x)} d_x^c J(x,u;h).
			\end{equation*}
			If, in addition, $-J(\cdot,u)$ is Clarke regular at $x$ for every $u\in U(x)$, then $-V$ is Clarke regular at $x$ and both relations above hold with equality.
			
			\item
			If $J(\cdot,u)$ is Fr\'echet differentiable for every $u\in U$ and $(x,u)\mapsto\nabla_xJ(x,u)$ is jointly continuous in norm, then $V$ is Clarke differentiable and $-V$ is Clarke regular. Moreover, for every $x\in X$ and $h\in\X$,
			\begin{align*}
				\partial^c V(x) & = \overline{\co} \{\nabla_x J(x,u) : u \in U(x)\},\\
				d^cV(x;h) & = \max_{u\in U(x)} \gen{\nabla_x J(x,u),h}_{\X}.
			\end{align*}
			If $U(x) = \{u^\circ\}$, then $V$ is Fr\'echet differentiable at $x$, with $\nabla V(x) = \nabla_x J(x,u^\circ)$.
		\end{enumerate}
		The closure of the convex hull is taken in the norm of $\X$.
	\end{theorem}
	\begin{proof}
		We apply \cite[Thm.~2.8.2]{Clarke_1990} to $-V(x) = \max_{u\in U}\left[- J(x,u)\right]$. The set of maximizers for $-J(x,\cdot)$ is exactly the set of minimizers for $J(x,\cdot)$, and $\partial^c V(x) = -\partial^c\left(-V(x) \right)$ \cite[Prop.~10.11]{Clarke_2013}.
		
		(a) The assumptions are those of Clarke's theorem for the functions $-J(\cdot,u)$, with the closed-graph assumption in the role of \cite[Def.~2.8.1]{Clarke_1990}. The right-hand side of Clarke's formula is the weak*-closed convex hull of the sets $\partial_x^c(-J)(x,u)$, $u\in U(x)$ \cite[p.~89]{Clarke_1990}, which gives the relations for $\partial^c V$. Those for $d^cV$ follow by taking support functions.
		
		Since $\X$ is a Hilbert space, under the Riesz identification, the weak* topology on $\X^*$ becomes the weak topology on $\X$. Weak and norm closures coincide for convex sets by the Hahn--Banach separation theorem \cite[Thm.~3.6]{Clarke_2013}, which justifies taking the closure in norm of $\X$ instead of the weak* closure in \cite[Thm.~2.8.2]{Clarke_1990}.
		
		(b) The formulas and the regularity of $-V$ are Corollary~2 of \cite[Thm.~2.8.2]{Clarke_1990}. The singleton case follows as in the proof of \cite[Thm.~10.22]{Clarke_2013}, with lower semicontinuity of $J(x,\cdot)$ in place of continuity.
	\end{proof}
	
	We now collect the derivatives and optimality conditions for all three levels of the design problem. The same adjoint supplies the sensitivities with respect to both the initial condition and the design. Define
	\begin{equation*}
		U(z_0,\theta):=\argmin_{u\in U_{ad}}J(z_0,u,\theta),
		\qquad
		Z_0(\theta):=\argmax_{z_0\in Z_0}V(z_0,\theta).
	\end{equation*}
	By \Cref{pp:existence}, the set $U(z_0,\theta)$ is nonempty for every $(z_0,\theta)\in Z_0\times K_{ad}$. Moreover, $Z_0(\theta)$ is nonempty for every $\theta\in K_{ad}$.
	
	\begin{theorem}[Optimality Conditions]\label{thm:optimality}
		Under \Cref{as:cost,as:state_continuity,as:sol}, the following statements hold.
		\begin{enumerate}[label=\textup{(\alph*)},leftmargin=*]
			\item \textbf{Control:}
			For every $(z_0,\theta)\in Z_0\times K_{ad}$, any optimal controller $u\in U(z_0,\theta)$, with adjoint state $p := p(\cdot;z_0,u,\theta)$, satisfies
			\begin{equation}\label{eq:control-condition}
				\gen{\nabla \ell(z(t)) + B(\theta)^*p(t),v-u(t)}_{\U}\ge0
			\end{equation}
			for all $v\in\U_{ad}$ and almost every $t\in[0,t_f]$. In particualr, $\nabla_u J = 0$ if $\mathcal U_{ad} = \mathcal U$.
			
			\item \textbf{Initial condition:}
			For every $(z_0,\theta)\in Z_0\times K_{ad}$ and $h_0\in\Z$,
			\begin{equation}\label{eq:val_ic_drv}
				d_{z_0}^cV(z_0,\theta;h_0) = \max_{u\in U(z_0,\theta)} \gen{p(0;z_0,u,\theta),h_0}_\Z,
			\end{equation}
			and
			\begin{equation}\label{eq:val_ic_diff}
				\partial_{z_0}^c V(z_0,\theta) = \overline\co \left\{p(0;z_0,u,\theta):u\in U(z_0,\theta)\right\},
			\end{equation}
			where $\overline\co$ is the closure of the convex hull. Consequently, every local maximizer $z_0^\circ\in Z_0$ of $V(\cdot,\theta)$ satisfies
			\begin{equation}\label{eq:worst_case_stat}
				0 \in \overline\co \left\{-p(0;z_0^\circ,u,\theta):u\in U(z_0^\circ,\theta)\right\} + N_{Z_0}(z_0^\circ).
			\end{equation}
			
			\item \textbf{Design:}
			For every $(z_0,\theta)\in Z_0\times K_{ad}$ and $h_\theta\in\K$,
			\begin{equation}\label{eq:val_dsgn_clrk}
				d_\theta^cV(z_0,\theta;h_\theta) = \max_{u\in U(z_0,\theta)} \gen{\nabla_\theta J(z_0,u,\theta),h_\theta}_{\R^d}.
			\end{equation}
			Moreover,
			\begin{equation}\label{eq:dsgn_clrk_drv_est}
				d_\theta^cW(\theta;h_\theta) \le \max_{\substack{z_0\in Z_0(\theta)\\u\in U(z_0,\theta)}} \gen{\nabla_\theta J(z_0,u,\theta),h_\theta}_{\R^d}, \qquad h_\theta\in\K,
			\end{equation}
			and
			\begin{equation}\label{eq:dsgn_clrk_diff_est}
				\partial^c W(\theta) \subset \mathcal G(\theta) := \co \left\{\nabla_\theta J(z_0,u,\theta): z_0\in Z_0(\theta),\ u\in U(z_0,\theta)\right\}.
			\end{equation}
			Thus every local minimizer $\theta^\circ\in K_{ad}$ of $W$ satisfies the Clarke stationary condition
			\begin{equation}\label{eq:dsgn_clrk_opt}
				0\in\mathcal G(\theta^\circ)+N_{K_{ad}}(\theta^\circ).
			\end{equation}
		\end{enumerate}
	\end{theorem}
	\begin{proof}
		Part~(a) follows from the maximum principle \cite[Thm.~4.1.6]{InfOptCtrl_LiYong_1995}.
		
		For parts~(b) and~(c), equip the bounded control set $\overline U_{ad}$ of \Cref{pp:existence} with the weak topology of $L^2(0,t_f;\U)$, in which it is compact and metrizable \cite[Thm.~3.20]{Clarke_2013}. By \cref{as:sol,as:cost} and \Cref{lm:reduced_cost,lm:sensitivity_continuity}, \Cref{thm:danskin}(b) then applies to $V$, both in $z_0$ and in $\theta$.
		
		(b) Since $\nabla_{z_0}J=p(0)$, this gives \cref{eq:val_ic_drv,eq:val_ic_diff}, and Clarke's necessary condition for the local minimizer $z_0^\circ$ of $-V(\cdot,\theta)$ gives \cref{eq:worst_case_stat}.
		
		(c) In $\theta$, the theorem gives \cref{eq:val_dsgn_clrk} and $\partial_\theta^cV(z_0,\theta) = \overline\co\{\nabla_\theta J(z_0,u,\theta): u\in U(z_0,\theta)\}$. Now let $(z_{0,k},\theta_k)\to (z_0,\theta)$ in $Z_0\times K_{ad}$ and $u_k\in U(z_{0,k},\theta_k)$. Along a subsequence, $u_k\rightharpoonup u$ in the weakly compact set $\overline U_{ad}$, and weak lower semicontinuity of $J$ and continuity of $V$ give
		\begin{equation*}
			J(z_0,u,\theta) \le \liminf_{k\to\infty}J(z_{0,k},u_k,\theta_k) = \lim_{k\to\infty}V(z_{0,k},\theta_k) = V(z_0,\theta).
		\end{equation*}
		Thus $u\in U(z_0,\theta)$, and $\nabla_\theta J(z_{0,k},u_k,\theta_k)\to\nabla_\theta J(z_0,u,\theta)$ by \Cref{lm:sensitivity_continuity}. With $\theta_k=\theta$ and $z_{0,k}\in Z_0(\theta)$, which is closed in $Z_0$, this shows that the set of gradients in \cref{eq:dsgn_clrk_diff_est} is compact, so $\mathcal G(\theta)$ is closed. With $u_k$ attaining the maximum in \cref{eq:val_dsgn_clrk}, it shows that $d_\theta^cV(\cdot,\cdot\,;h_\theta)$ is upper semicontinuous for every $h_\theta\in\K$, so $\partial_\theta^cV$ has a closed graph in the sense of \Cref{thm:danskin}(a).
		
		Finally, apply \Cref{thm:danskin}(a) to $-W=\min_{z_0\in Z_0}\left[-V(z_0,\cdot)\right]$, with $Z_0$ in the role of $U$; its assumptions hold because $V$ is Lipschitz on $Z_0\times K_{ad}$ by \Cref{pp:existence}(b) and $\partial_\theta^c(-V)=-\partial_\theta^cV$. Changing signs and inserting the formulas for $\partial_\theta^cV$ and $d_\theta^cV$ gives \cref{eq:dsgn_clrk_diff_est,eq:dsgn_clrk_drv_est}, and Clarke's necessary condition for a local minimizer of $W$ over $K_{ad}$ then gives \eqref{eq:dsgn_clrk_opt}.
	\end{proof}
	
	If the optimal controller is unique, we can compute the Clarke subdifferential exactly, and moreover, $W$ is Clarke regular. In this case, Clarke and directional stationarity agree; see \cite{NotionStationary_LiSoMa_2020}.
	
	\begin{corollary}[Unique optimal controls]\label{cr:unique_ctrl}
		Under \cref{as:cost,as:state_continuity,as:sol}, the following statements hold.
		\begin{enumerate}[label=\textup{(\alph*)},leftmargin=*]
			
			\item \textbf{Initial state.} If $U(z_0,\theta)=\{u(z_0,\theta)\}$ is a singleton, then $V(\cdot,\theta)$ is Fr\'echet differentiable and Clarke regular at $z_0$, with
			\begin{equation}\label{eq:unique_ic_gradient}
				\nabla_{z_0}V(z_0,\theta)=p(0;z_0,u(z_0,\theta),\theta).
			\end{equation}
			In particular, a local maximizer $z_0^\circ$ with a unique optimal control satisfies
			\begin{equation}\label{eq:unique_ic_stationarity}
				\gen{p(0;z_0^\circ,u(z_0^\circ,\theta),\theta),z_0-z_0^\circ}_{\Z}\le0
				\quad\text{for all }z_0\in Z_0.
			\end{equation}
			
			\item \textbf{Design.} Fix $\theta$. If $U(z_0,\theta)=\{u(z_0,\theta)\}$ is a singleton for every $z_0\in Z_0(\theta)$, then $W$ is Clarke regular at $\theta$ with
			\begin{equation}\label{eq:dsgn_clrk_diff}
				\partial^cW(\theta)=\mathcal G(\theta)
				=\co\{\nabla_\theta J(z_0,u(z_0,\theta),\theta):z_0\in Z_0(\theta)\},
			\end{equation}
			and
			\begin{equation}\label{eq:dsgn_clrk_drv}
				d^cW(\theta;h)=\max_{z_0\in Z_0(\theta)}\gen{\nabla_\theta J(z_0,u(z_0,\theta),\theta),h},\qquad h\in\R^d.
			\end{equation}
		\end{enumerate}
	\end{corollary}
	\begin{proof}
		(a) By the singleton case of \Cref{thm:danskin}(b), $V(\cdot,\theta)$ is Fr\'echet differentiable at $z_0$ and \cref{eq:unique_ic_gradient} holds. The Clarke subdifferential is therefore $\{p(0)\}$, so $V(\cdot,\theta)$ is Clarke regular at $z_0$, and \cref{eq:worst_case_stat} becomes $p(0)\in N_{Z_0}(z_0^\circ)$, which is \cref{eq:unique_ic_stationarity}.
		
		(b) Likewise, $V(z_0,\cdot)$ is Clarke regular at $\theta$ for every $z_0\in Z_0(\theta)$. This is the additional assumption of \Cref{thm:danskin}(a) as applied to $-W$ in the proof of \Cref{thm:optimality}, so $W$ is Clarke regular at $\theta$ and \cref{eq:dsgn_clrk_drv_est,eq:dsgn_clrk_diff_est} hold with equality. Since each $U(z_0,\theta)$ is a singleton, these are \cref{eq:dsgn_clrk_diff,eq:dsgn_clrk_drv}.
	\end{proof}
	
	\section{Algorithm}\label{sec:algorithm}
	
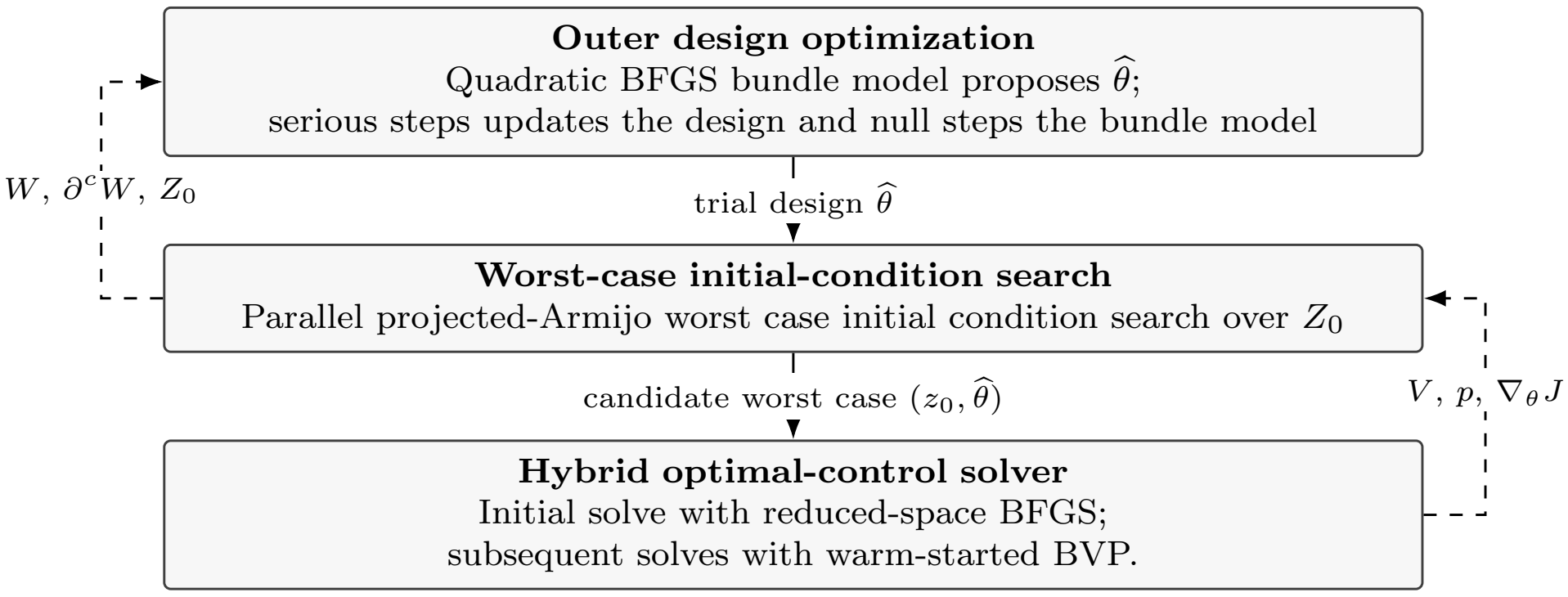
\begin{figure}[htbp]
		\centering
		\begin{tikzpicture}[
			node distance=7mm,
			stage/.style={
				draw=black!75,
				fill=black!3,
				rounded corners=1.5pt,
				line width=0.55pt,
				text width=0.76\columnwidth,
				align=center,
				inner xsep=4pt,
				inner ysep=4pt,
				font=\footnotesize
			},
			call/.style={-{Latex[length=1.8mm]},line width=0.55pt},
			result/.style={-{Latex[length=1.8mm]},line width=0.55pt,dashed},
			label/.style={font=\scriptsize,fill=white,inner sep=1pt,align=center}
			]
			\node[stage] (bundle) {
				\textbf{Outer design optimization}\\
				Quadratic BFGS bundle model proposes $\widehat\theta$;\\
				serious steps updates the design and null steps the bundle model
			};
			\node[stage,below=of bundle] (oracle) {
				\textbf{Worst-case initial-condition search}\\
				Parallel projected-Armijo worst case initial condition search over $Z_0$
			};
			\node[stage,below=of oracle] (control) {
				\textbf{Hybrid optimal-control solver}\\
				Initial solve with reduced-space BFGS; \\ subsequent solves with warm-started BVP.
			};
			
			\draw[call] (bundle.south) --
			node[label] {trial design $\widehat\theta$} (oracle.north);
			\draw[call] (oracle.south) --
			node[label] {candidate worst case $(z_0,\widehat\theta)$} (control.north);
			
			\draw[result] (control.east) -- ++(5mm,0) |-
			node[label,pos=0.28] {$V$, $p$, $\nabla_\theta J$} (oracle.east);
			\draw[result] (oracle.west) -- ++(-5mm,0) |-
			node[label,pos=0.25] {$W$, $\partial^c W$, $Z_0$} (bundle.west);
		\end{tikzpicture}
		\caption{High-level structure of the nested numerical method. Solid arrows denote calls to inner solvers and dashed arrows denote returned (approximated) values and derivatives.}
		\label{fig:algorithm_overview}
	\end{figure}

	In this section, we describe the numerical method used to solve the optimal actuator design problem, summarized in \cref{fig:algorithm_overview}. The method has three levels. For fixed initial condition and design, the optimal-control problem is solved using a hybrid direct gradient based and boundary-value solver. For each design, the worst initial conditions are approximated by a projected gradient ascent algorithm with multiple starts. Finally, the design is optimized using a quadratic BFGS bundle method adapted from \cite{Bundle_Noll_2013,Bundle_Hertlein_Ulbrich_2019}. The bundle method accommodates nonsmooth objective functions and inexact evaluations of both function values and subgradients.
	
	The necessary conditions in \Cref{thm:optimality}(c) are looser than typical Clarke stationarity. However, they still provide a descent criterion since, any direction $h_\theta$ satisfying $\max_{g\in\mathcal G(\theta)}\gen{g,h_\theta}<0$ is  a descent direction.
	
	For simplicity, this numerical scheme assumes that $U(z_0,\theta)$ is a singleton throughout $Z_0\times K_{ad}$.
	Since the control is affine, this assumption will hold  when the solution to the adjoint system is unique and $r$ is strictly convex. When the optimal control is unique, the exact design formulas \cref{eq:dsgn_clrk_drv,eq:dsgn_clrk_diff} apply at every design evaluated by the algorithm, and $\nabla_{z_0}V(z_0,\theta)=p(0;z_0,u(z_0,\theta),\theta)$ supplies the worst-case ascent direction.
	
	We work with finite dimensional spaces, say $\Z:=\R^n$, and $\U:=\R^m$. Consider a quadratic cost functional with no design penalty
	\begin{equation*}
		J(z_0, u, \theta) = \int_0^{t_f} \gen{z(t; z_0, u, \theta), Q z(t; z_0, u, \theta)}_\Z + \gen{u(t), R u(t)}_\U \,dt,
	\end{equation*}
	for $Q\in\LC(\Z)$ self-adjoint and positive semidefinite, and $R\in\LC(\U)$ self-adjoint and coercive. We will assume the control is unconstrained, so that $\mathcal U_{ad}=\U$, and the initial conditions belong to the unit ball $Z_0 := \left\{ z\in\R^n : \norm{z}\leq1 \right\}$. In this setting, the control-input operator is a matrix $B(\theta)\in\R^{n\times m}$ and $D_\theta B(\theta)\in\LC(\R^d,\R^{n\times m})$ is the Jacobian of the matrix-valued map $B$.
	
	For a fixed initial condition and design, the optimal control is characterized by the maximum principle. The optimal control is $u^\circ(t) = -\frac{1}{2}R^{-1}B(\theta)^\top p^\circ(t)$ where $p^\circ$ is the  adjoint state found by solving the two-point boundary-value problem (BVP)
	\begin{subequations}\label{eq:optimality_bvp}
		\begin{align}
			&\dot z^\circ = Az^\circ + f(z^\circ) -\frac{1}{2}B(\theta)R^{-1}B(\theta)^\top p^\circ,\\
			& z^\circ(0) =z_0,\\
			&\dot p^\circ = -\left(A + D f(z^\circ)\right)^\top p^\circ-2Qz^\circ,\\
			& p^\circ(t_f)=0.
		\end{align}
	\end{subequations}

	\subsection{Inner level: Optimal control}
	
	For a fixed $\theta$, approximating the set of worst-case initial conditions $Z_0(\theta)$ requires repeatedly solving the optimal control problem for a sequence of changing initial conditions. To do this efficiently, the first problem in a sequence is solved using a direct reduced-space method. Subsequent problems are solved using a two-point boundary value problem solver warm-started from the previous solution. The BVP solver is used because it provides fast and accurate solutions when initialized with a good warm start.
	
	In the direct method, the control is represented by its values on a uniform time grid and interpolated linearly between nodes. For each control vector, the state equation is integrated forward and the adjoint equation backward using MATLAB's \texttt{ode15s}. The cost and reduced gradient $\nabla_u J(t) = 2Ru(t)+B(\theta)^\top p(t)$ are integrated on each time interval using two-point Gauss--Legendre quadrature. The resulting finite-dimensional problem is minimized using the BFGS algorithm in MATLAB's \texttt{fminunc}, initialized with the zero control.
	
	After the initial solve, subsequent problems are solved from the optimality system \cref{eq:optimality_bvp} using MATLAB's \texttt{bvp4c}, which implements a fourth-order accurate, three-stage Lobatto Illa collocation formula. If $z_0^{\mathrm{old}}$ and $z_0^{\mathrm{new}}$ are the previous and new initial conditions, the state guess is corrected according to $z^{\mathrm{guess}}(t) = z^{\mathrm{old}}(t) + \left(1-t/t_f\right)\left(z_0^{\mathrm{new}}-z_0^{\mathrm{old}}\right)$, while the previous adjoint is left unchanged. This imposes the new initial condition and leaves the terminal state guess unchanged. If the BVP solve succeeds, its solution is stored for the next call. If it fails, the problem is solved using the direct method and the resulting trajectories replace the stored warm start.

	\subsection{Middle level: Worst initial-condition}
	
	For a fixed design $\theta$, we approximate the worst-case value using multistart projected gradient ascent with an Armijo line search. When the optimal control is unique, \Cref{cr:unique_ctrl} (b) gives the initial-condition gradient $g:=\nabla_{z_0}V(z_0,\theta)=p(0)$. At an interior point of $Z_0$, the ascent direction is $d=g$. At a boundary point, the gradient is projected onto the tangent cone of the unit ball. An admissible step size is then selected using an Armijo line search \cite{Armijo_1966}. When the direction is tangential to the unit ball, the trial points remain on its boundary. See \Cref{alg:worst_case_armijo} for details.
	
	Since $V(\cdot,\theta)$ is generally nonconcave, the ascent may converge to different local maximizers. We therefore sample $N$ initial points uniformly from $Z_0$ and include the active points from the previous design as additional warm starts. The ascent runs are performed in parallel, with $N$ chosen according to the available number of workers.
	
	\begin{algorithm}[t!]
		\caption{Multistart projected Armijo worst-case oracle}
		\label{alg:worst_case_armijo}
		\begin{algorithmic}[1]
			\Require Design $\theta$, number of random starts $N$, previous active set $\widehat Z_{\mathrm{prev}}$, initial step size $\alpha_0>0$, decrease factor $\beta\in(0,1)$, improvement factor $c_A\in(0,1)$, maximum backtracks $N_{\mathrm{bt}}$, maximum iterations $k_{\max}$, and tolerances $\varepsilon_z,\varepsilon_{\mathrm{act}},\varepsilon_{\mathrm{merge}}>0$.
			\State Sample $\{z_0^{0,j}\}_{j=1}^N$ uniformly from $Z_0$.
			\State $\widehat Z_{\mathrm{start}}\gets\{z_0^{0,j}\}_{j=1}^N\cup\widehat Z_{\mathrm{prev}}$.
			\State $\widehat Z_0(\theta)\gets\emptyset$.
			\ForAll{$z_0^0\in\widehat Z_{\mathrm{start}}$}
			\State Evaluate $V^0:=V(z_0^0,\theta)$ and $g^0:=p^0(0)$ using the direct method.
			\For{$k=0,1,\ldots,k_{\max}-1$}
			\State Select the ascent direction
			\begin{equation*}
				d^k\gets
				\begin{cases}
					g^k,
					& \text{if } \norm{z_0^k}<1
					\text{ or } (z_0^k)^\top g^k\leq0,\\
					g^k-\dfrac{(z_0^k)^\top g^k}{\norm{z_0^k}^2}z_0^k,
					& \text{otherwise}.
				\end{cases}
			\end{equation*}
			\vspace{2pt}
			\If{$\norm{d^k}\leq\varepsilon_z$}
			\State \textbf{break}.
			\EndIf
			\State $\alpha\gets\alpha_0$ and $\mathrm{accepted}\gets\mathrm{false}$.
			\For{$i=0,1,\ldots,N_{\mathrm{bt}}$}
			\State $\displaystyle z_0^{\mathrm{trial}} \gets \frac{z_0^k+\alpha d^k} {\max\{1,\norm{z_0^k+\alpha d^k}\}}$.
			\vspace{5pt}
			\State Evaluate $V^{\mathrm{trial}}:=V(z_0^{\mathrm{trial}},\theta)$ using the warm-started BVP solver.
			\If{$V^{\mathrm{trial}}\geq V^k+c_A\alpha (g^k)^\top d^k$}
			\State $\mathrm{accepted}\gets\mathrm{true}$.
			\State \textbf{break}.
			\EndIf
			\State $\alpha\gets\beta\alpha$.
			\EndFor
			\If{$\mathrm{accepted}=\mathrm{false}$}
			\State \textbf{break}. \Comment{line search failed}
			\EndIf
			\State Accept $z_0^{k+1}\gets z_0^{\mathrm{trial}}$, $V^{k+1}\gets V^{\mathrm{trial}}$, and $g^{k+1}\gets p^{\mathrm{trial}}(0)$.
			\State Store the accepted control solution as the next warm start.
			\EndFor
			\State Add the final point and value to $\widehat Z_0(\theta)$.
			\EndFor
			\vspace{5pt}
			\State $\widehat W(\theta)\gets\max_{z_0\in\widehat Z_0(\theta)}V(z_0,\theta)$.
			\State Remove points satisfying $V(z_0,\theta)<\widehat W(\theta)-\varepsilon_{\mathrm{act}}$ from $\widehat Z_0(\theta)$.
			\State Merge points within distance $\varepsilon_{\mathrm{merge}}$, retaining the point with the larger value.
			\State $\widehat G(\theta)\gets\left\{\nabla_\theta J(z_0,u^\circ(z_0,\theta),\theta): z_0\in\widehat Z_0(\theta)\right\}$.
			\State \Return $\widehat W(\theta)$, $\widehat G(\theta)$, and $\widehat Z_0(\theta)$.
		\end{algorithmic}
	\end{algorithm}
	
	Let $z_0^j$, $j=1,\dots,N_0$, denote the locally stationary points returned by the worst-case oracle. For an activity tolerance $\varepsilon_{act}\ge0$, define
	\begin{equation*}
		\widehat W(\theta) := \max_{1\leq j\leq N_0}V(z_0^j,\theta),
		\qquad
		\widehat Z_0(\theta) := \left\{ z_0^j : V(z_0^j,\theta) \geq \widehat W(\theta)-\varepsilon_{act} \right\}.
	\end{equation*}
	Nearly identical active points are merged to avoid duplicate gradients. The resulting gradient set is
	\begin{equation*}
		\widehat G(\theta) := \left\{\nabla_\theta J(z_0,u^\circ(z_0,\theta),\theta) : z_0\in\widehat Z_0(\theta) \right\}.
	\end{equation*}
	It provides the approximations
	\begin{equation*}
		W(\theta) \approx \widehat W(\theta),
		\qquad
		d^cW(\theta;h) \approx \max_{g\in\widehat G(\theta)}\gen{g,h},
		\qquad
		\partial^c W(\theta) \approx \co\widehat G(\theta).
	\end{equation*}
	
	\subsection{Outer level: Best actuator design}
	
	\begin{algorithm}[t!]
		\caption{Quadratic BFGS bundle method}
		\label{alg:bundle}
		\begin{algorithmic}[1]
			\Require $\theta_0\in K_{\mathrm{ad}}$, initial $\tau>0$, bundle limit $M_{\max}$, BFGS memory $L$, and $0<\gamma<\Gamma<1$, $\gamma<\widetilde\gamma<1$.
			\State Evaluate $(W_0,\widehat G(\theta_0))$ using \cref{alg:worst_case_armijo}.
			\State Store $\theta_0$ and its representative subgradient.
			\For{$j=0,1,\ldots$ until the stopping test holds}
			\State Reconstruct $H_j$ from the latest $L$ trial pairs and choose $\tau$ so that $H_j+\tau I\succ0$.
			\State Initialize $\mathcal M_{j,1}$ with the exactness planes at $\theta_j$.
			\For{$k=1,2,\ldots$}
			\State Solve \cref{eq:bundle_subproblem}; evaluate the oracle at $\widehat\theta_{j,k}$; form the new planes and $\Delta_{j,k}$, $\rho_{j,k}$, $\widetilde\rho_{j,k}$.
			\State Store $\widehat\theta_{j,k}$ and its representative subgradient.
			\If{$\rho_{j,k}\geq\gamma$}\Comment{serious step}
			\State $(\theta_{j+1},W_{j+1})\gets(\widehat\theta_{j,k},\widehat W_{j,k})$.
			\State If $\rho_{j,k}\geq\Gamma$, set $\tau\gets\tau/2$.
			\State \textbf{break}.
			\Else \Comment{null step}
			\State Aggregate and truncate the augmented bundle to obtain $\mathcal M_{j,k+1}$.
			\State If $\widetilde\rho_{j,k}\geq\widetilde\gamma$, set $\tau\gets2\tau$.
			\EndIf
			\EndFor
			\EndFor
			\State \Return $\theta_j$.
		\end{algorithmic}
	\end{algorithm}
	
	The approximate worst-case objective is minimized using an adaption of the finite-dimensional nonconvex proximity-control bundle method in \cite{Bundle_Noll_2013}. We use the cutting-plane aggregation and limited-memory BFGS strategies described in \cite{Bundle_Hertlein_Ulbrich_2019}. We refer to these papers for further details and convergence analysis.
	
	The main idea is to construct a local model of the objective around a serious iterate. This model proposes a trial design. If the trial produces sufficient decrease, it becomes the next serious iterate. Otherwise, a null step is taken: the design remains unchanged, but the new function evaluation and subgradient information are used to improve the model.
	
	Let $\theta_j\in K_{\mathrm{ad}}$ be the current serious iterate and $W_j:=\widehat W(\theta_j)$. Each $g\in\widehat G(\theta_j)$ defines an exactness plane
	\begin{equation*}
		m_{0,g}(\theta) := W_j+g^\top(\theta-\theta_j).
	\end{equation*}
	At a trial point $\widehat\theta$ with value $\widehat W:=\widehat W(\widehat\theta)$, each $g\in\widehat G(\widehat\theta)$ defines the downshifted plane
	\begin{align*}
		s(\widehat\theta,g;\theta_j) &:= \left[ \widehat W+g^\top(\theta_j-\widehat\theta)-W_j \right]_+ +c\norm{\widehat\theta-\theta_j}^2,\\
		m_{\widehat\theta,g}(\theta) &:= \widehat W+g^\top(\theta-\widehat\theta) -s(\widehat\theta,g;\theta_j),
	\end{align*}
	for some $c>0$. The downshift prevents trial planes from overestimating the objective at the serious iterate. Given a finite collection of planes $\mathcal M_{j,k}$ at the $k^{th}$ null step, the bundle model is
	\begin{equation*}
		m_{j,k}(\theta) := \max_{m\in\mathcal M_{j,k}}m(\theta).
	\end{equation*}
	
	For a symmetric curvature approximation $H_j$ and proximity parameter $\tau_{j,k}$, the trial point is obtained from
	\begin{equation}\label{eq:bundle_subproblem}
		\widehat\theta_{j,k} \in \argmin_{\theta\in K_{\mathrm{ad}}}
		\left\{ m_{j,k}(\theta) +\frac{1}{2}(\theta-\theta_j)^\top H_j(\theta-\theta_j) +\frac{\tau_{j,k}}{2}\norm{\theta-\theta_j}^2 \right\}.
	\end{equation}
	Introducing an epigraph variable gives a convex quadratic program when $H_j+\tau_{j,k}I$ is positive definite. The proximity parameter controls the distance of the trial point from the serious iterate. It is increased when the model is poor and may be decreased after a successful step.
	
	The multipliers from solving the quadratic program are also used to limit the bundle size using a classical approach \cite{Kiwiel_1983}. If $\lambda_i^{j,k}$ is the normalized multiplier of plane $m_i$, the aggregate plane is
	\begin{equation*}
		m_{j,k}^* := \sum_{m_i\in\mathcal M_{j,k}} \lambda_i^{j,k}m_i, \quad \text{s.t.} \quad \lambda_i^{j,k}\geq0, \qquad\sum_i\lambda_i^{j,k}=1.
	\end{equation*}
	After a null step, we retain the exactness planes, the new planes, the aggregate plane, and the old planes with the largest multipliers, up to the bundle-size limit. After a serious step, we initialize a new bundle with the exactness planes at the new serious iterate.
	
	To construct $H_j$, each evaluated trial point $\widetilde\theta_i$ is assigned the representative subgradient
	\begin{equation*}
		\widetilde g_i := \frac{1}{|\widehat G(\widetilde\theta_i)|} \sum_{g\in\widehat G(\widetilde\theta_i)}g,
	\end{equation*}
	noting that $\widetilde g_i\in \co\widehat G(\widetilde\theta_i)$.
	The matrix $Q_j$ is reconstructed from the identity using BFGS updates applied to the most recent $L$ trial pairs. It is then fixed throughout the null-step inner loop.
	
	For a trial point, let $d_{j,k}=\widehat\theta_{j,k}-\theta_j$ and $q_{j,k}=\frac12d_{j,k}^\top H_jd_{j,k}$, and define
	\begin{align*}
		\Delta_{j,k}&:=W_j-m_{j,k}(\widehat\theta_{j,k})-q_{j,k},\\
		\rho_{j,k}&:=\frac{W_j-\widehat W_{j,k}}{\Delta_{j,k}},\\
		\widetilde\rho_{j,k}&:=
		\frac{W_j-\widehat m_{j,k}(\widehat\theta_{j,k})-q_{j,k}}
		{\Delta_{j,k}},
	\end{align*}
	where $\widehat m_{j,k}$ is the maximum of the new planes. \Cref{alg:bundle} summarizes the resulting method.
	
	\section{Numerical results} \label{sec:numerics}
	
	We evaluate the proposed method on four problems: a three-zone LQR system, the one-dimensional heat equation, an Euler--Bernoulli beam, and a two-dimensional Burgers equation. The first three problems are linear and admit an exact Riccati-based characterization of the worst-case objective. These exact objectives are used only to validate the proposed method and are not supplied to the algorithm. The Burgers equation tests the method in the nonlinear setting, where no corresponding Riccati characterization is available.
	
	All PDE models are discretized using spectral Galerkin approximations, and the admissible initial conditions form the Euclidean unit ball in the resulting discretized state space. The worst-caase oracle uses $32$ random initial points, together with active initial conditions retained from the preceding design. Each projected-gradient run uses at most $50$ iterations, with $\alpha_0=1$, $\beta=0.5$, and tolerances $\varepsilon_z=10^{-5}$, $\varepsilon_{\mathrm{act}}=10^{-6}$, and $\varepsilon_{\mathrm{merge}}=10^{-2}$. The bundle method uses a maximum bundle size and BFGS memory of $10$ and terminates at a tolerance of $10^{-4}$. The random-number generator is initialized with a fixed seed for reproducibility.
	
	All computations were performed in MATLAB R2024a on a server running Ubuntu 24.04.4 LTS with a 32-core AMD EPYC 7513 processor and 251 GiB of memory. The multistart searches for worst-case initial conditions were performed in parallel using 32 workers.
	
	\begin{figure}[t]
		\centering
		\subfloat[Three-zone LQR problem.]{\label{fig:nonsmooth_lqr}\includegraphics[width=0.48\columnwidth]{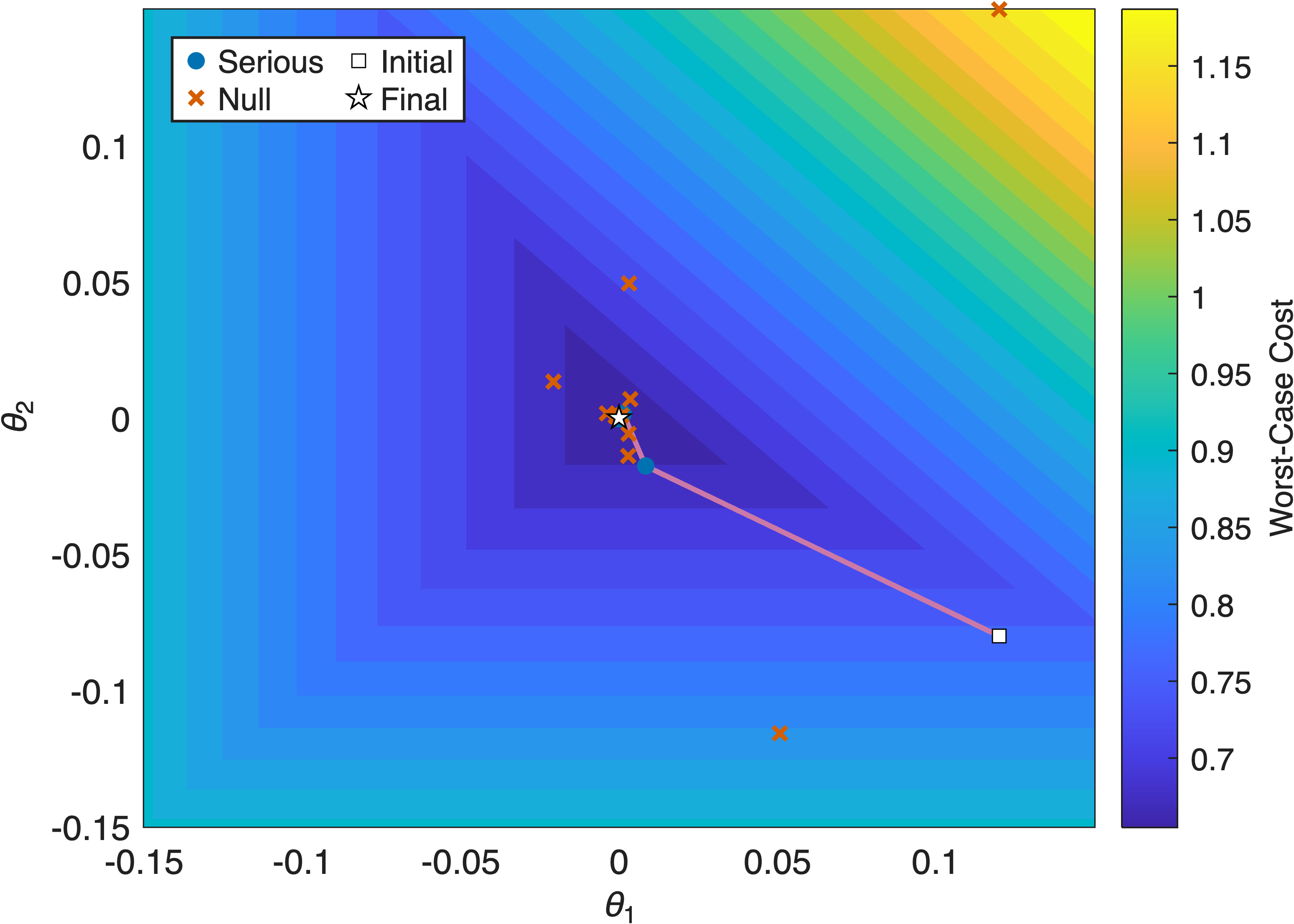}}
		\hfill
		\subfloat[One-dimensional heat equation.]{\label{fig:heat_1d_design}\includegraphics[width=0.48\columnwidth]{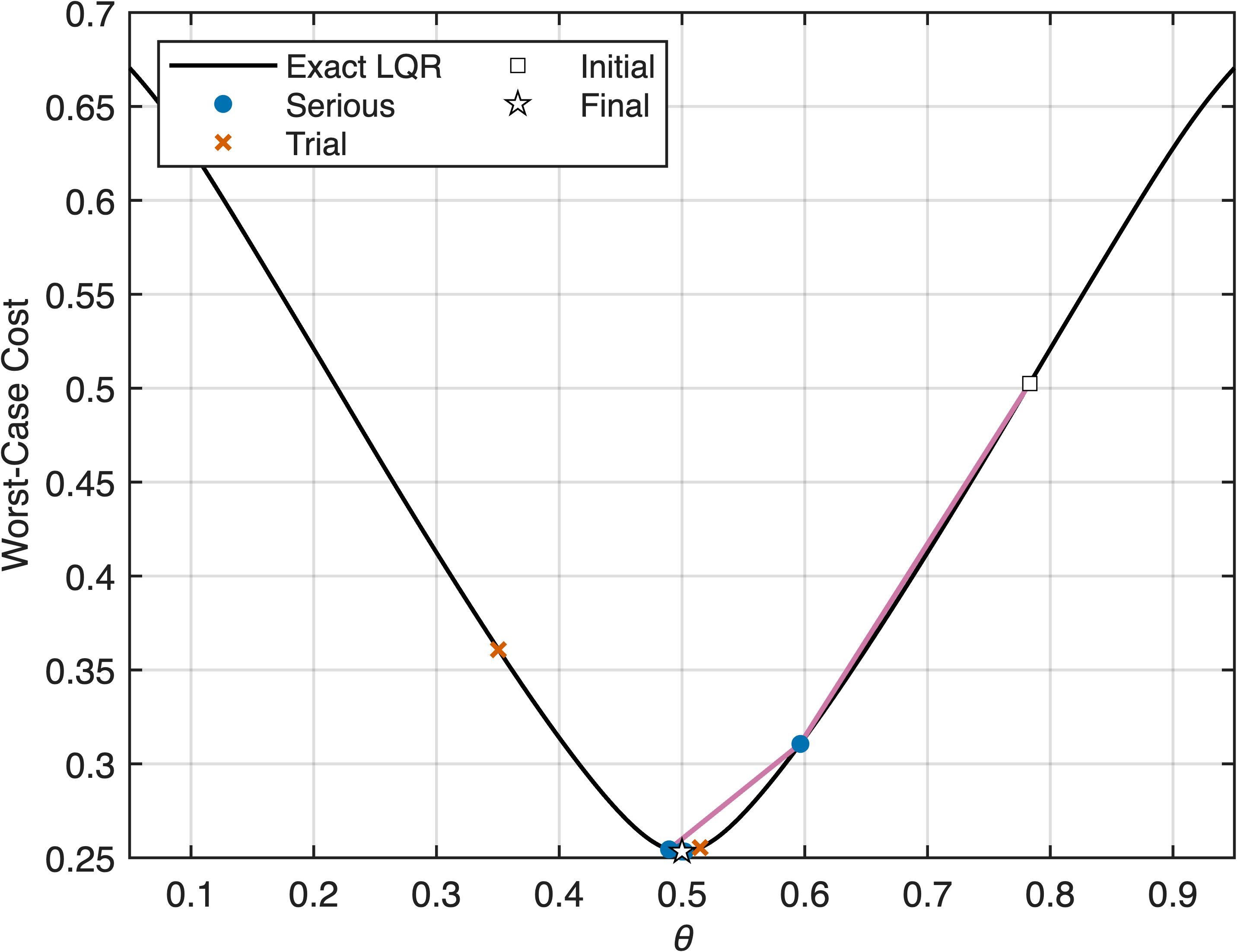}}
		\caption{Optimization results for the nonsmooth three-zone LQR and a one-dimensional heat equation with a single actuator \cref{ex:heat_noSaddle}. Design iterates are superimposed on the exact worst-case objectives obtained from the corresponding Riccati operators. The Riccati solutions are used only for validation. Serious and null steps and the initial and final designs are indicated.}
		\label{fig:lqr_design_examples}
	\end{figure}
	
	\begin{example}[Three-Zone LQR Problem]
		Consider the finite-dimensional system
		\begin{equation*}
			\dot z=-0.4z+B(\theta)u, \qquad B(\theta)= \diag\left( \frac{1}{3}+\theta_1,\, \frac{1}{3}+\theta_2,\, \frac{1}{3}-\theta_1-\theta_2 \right),
		\end{equation*}
		with $Q=I_3$, $R=0.1I_3$, $t_f=5$, and $\theta\in[-0.15,0.15]^2$. Denote the diagonal entries of $B(\theta)$ by $b_1(\theta)$, $b_2(\theta)$, and $b_3(\theta)$. These positive coefficients represent a fixed control capacity distributed among three zones, with $b_1(\theta) + b_2(\theta) + b_3(\theta) = 1$.
		
		For a fixed design $ V(z_0,\theta) = z_0^\top\Pi(0;\theta)z_0$, and $W(\theta) = \lambda_{\max} \left(\Pi(0;\theta)\right)$, where $\Pi$ solves the finite-horizon Riccati equation. Since the dynamics and cost are diagonal, the Riccati operator is also diagonal with its largest eigenvalue corresponding to the zone with the  least control capacity. If this is zone~$i$, the worst-case initial conditions are $z_0=\pm e_i$, where $e_i$ is the $i$th coordinate vector. Specifically, zone~1 is worst when $\theta_1<\theta_2$ and $2\theta_1+\theta_2<0$; zone~2 when $\theta_2<\theta_1$ and $\theta_1+2\theta_2<0$; and zone~3 when $2\theta_1+\theta_2>0$ and $\theta_1+2\theta_2>0$. When zones tie for the smallest capacity, their optimal costs coincide but have different design gradients, making their maximum $W$ nonsmooth. Starting from $\theta_0=(0.12,-0.08)$, the bundle method approaches the symmetric design $\theta=(0,0)$ and reduces the worst-case cost from $0.7719$ to $0.6548$, a reduction of approximately $15.2\%$.
		
		As shown in \cref{fig:lqr_design_examples}, the bundle iterates approach the minima of the exact objectives despite the presence of nonsmooth switching points. Null steps occur near changes in the active worst-case initial condition, where a single smooth local model does not adequately represent the objective. The resulting additional cutting planes allow the bundle model to capture these changes.
		\hfill$\triangleleft$
	\end{example}
	
	\begin{example}[One-Dimensional Heat Equation]
		We next apply the method to the heat equation introduced in \cref{ex:heat_noSaddle}. In addition to illustrating the absence of a saddle point, this problem provides a distributed-parameter benchmark for which the exact worst-case objective can be computed from the Riccati operator. Unlike the simultaneous GDA approach, the proposed bundle method converges to the Riccati-verified optimal design. The equation is discretized using the first eight sine modes, with $t_f=5$. The algorithm moves the actuator toward the midpoint of the domain and reduces the worst-case cost from $0.5028$ to $0.2533$, a reduction of approximately $49.6\%$.
		\hfill$\triangleleft$
	\end{example}
	
\begin{figure}[t]
		\centering
		\includegraphics[width=0.48\columnwidth]{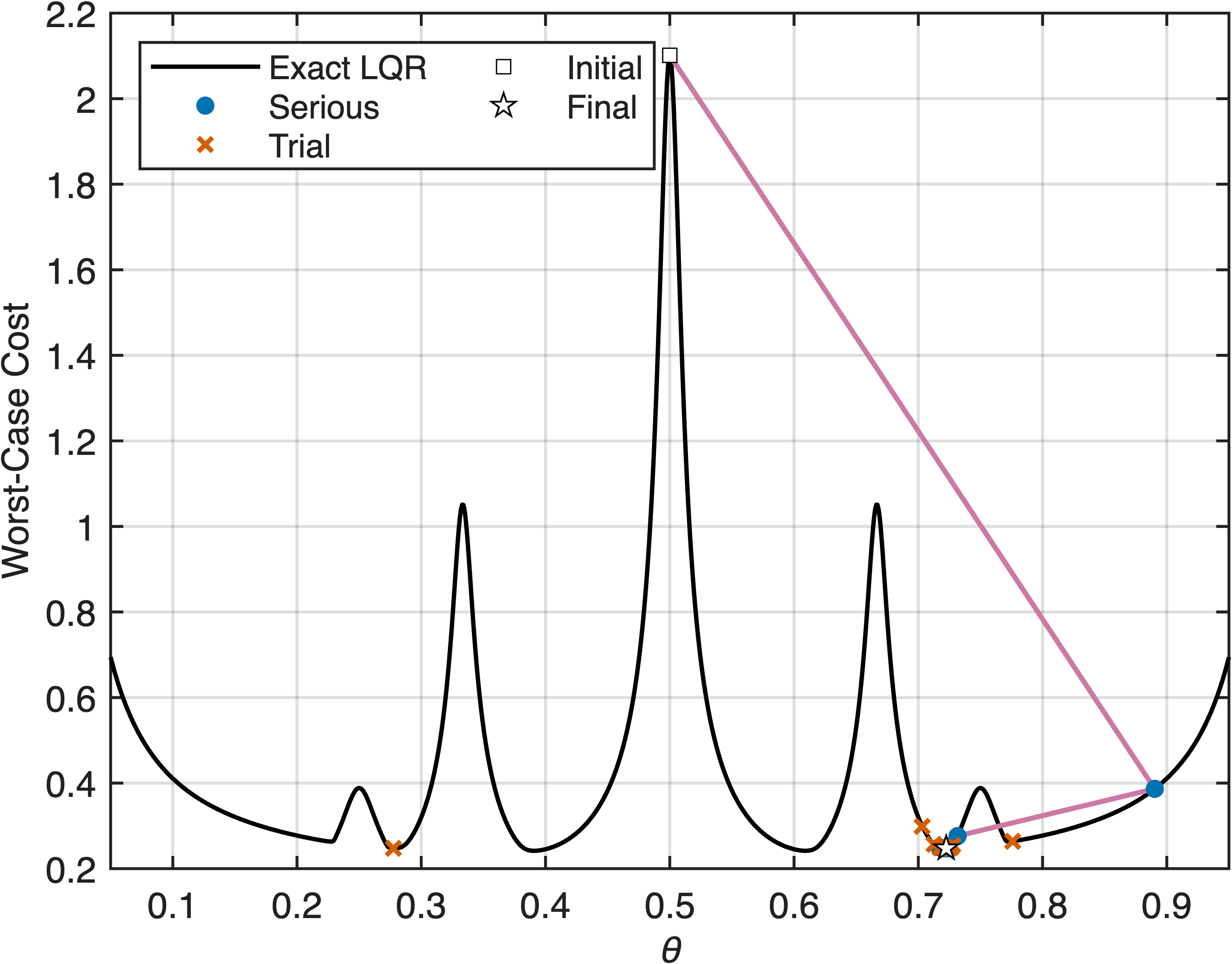}
		\caption{Optimization results for the Euler-Bernoulli beam equation. The design iterates for the beam problem superimposed on the exact Riccati-based worst-case objective. Serious and null steps and the initial and final designs are indicated.}
		\label{fig:beam_cost}
	\end{figure}

\begin{figure}[t]
		\centering
		\subfloat[Optimal controls.]{\label{fig:beam_controllers}\includegraphics[width=0.48\columnwidth]{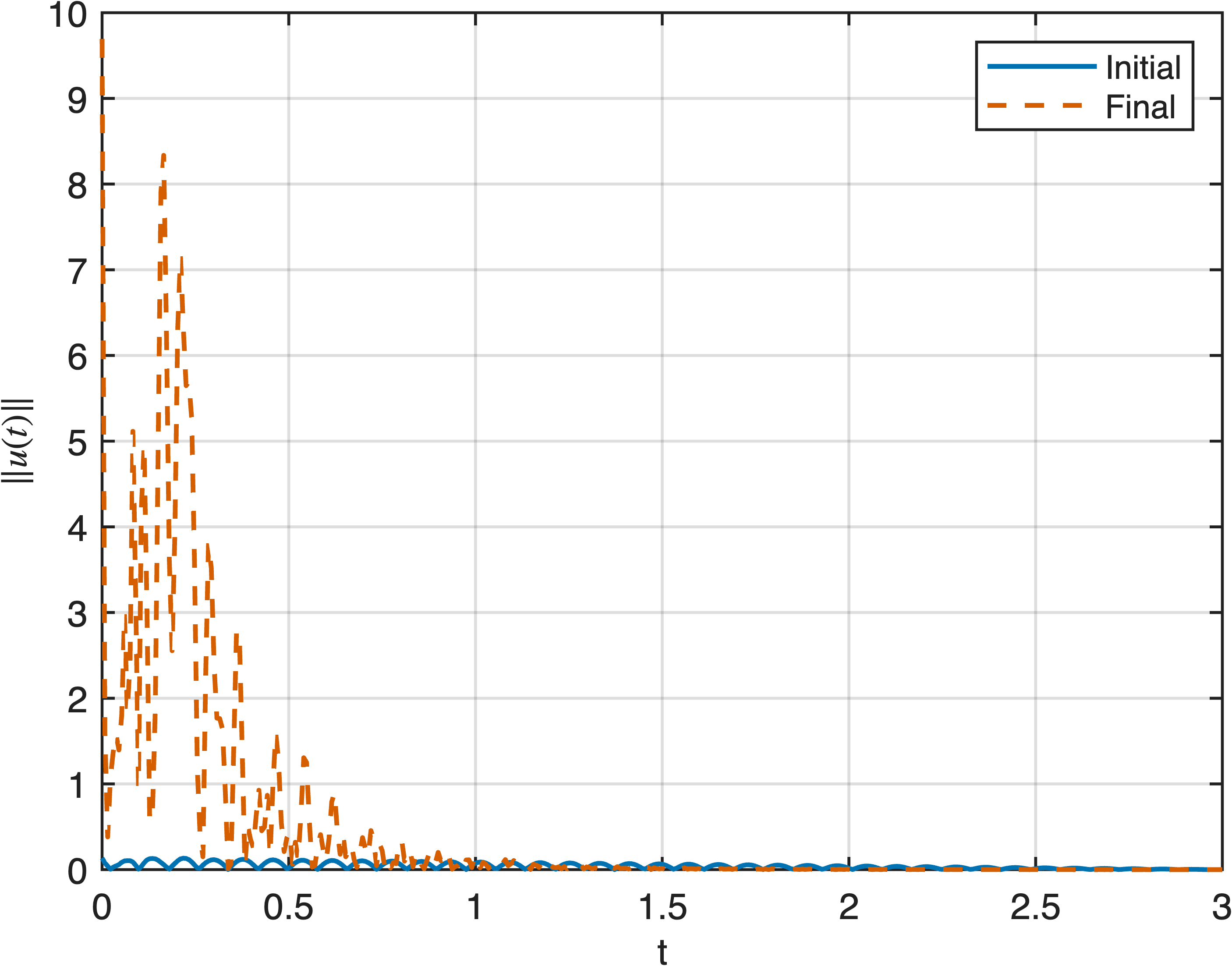}}
		\hfill
		\subfloat[State norms.]{\label{fig:beam_trajectories}\includegraphics[width=0.48\columnwidth]{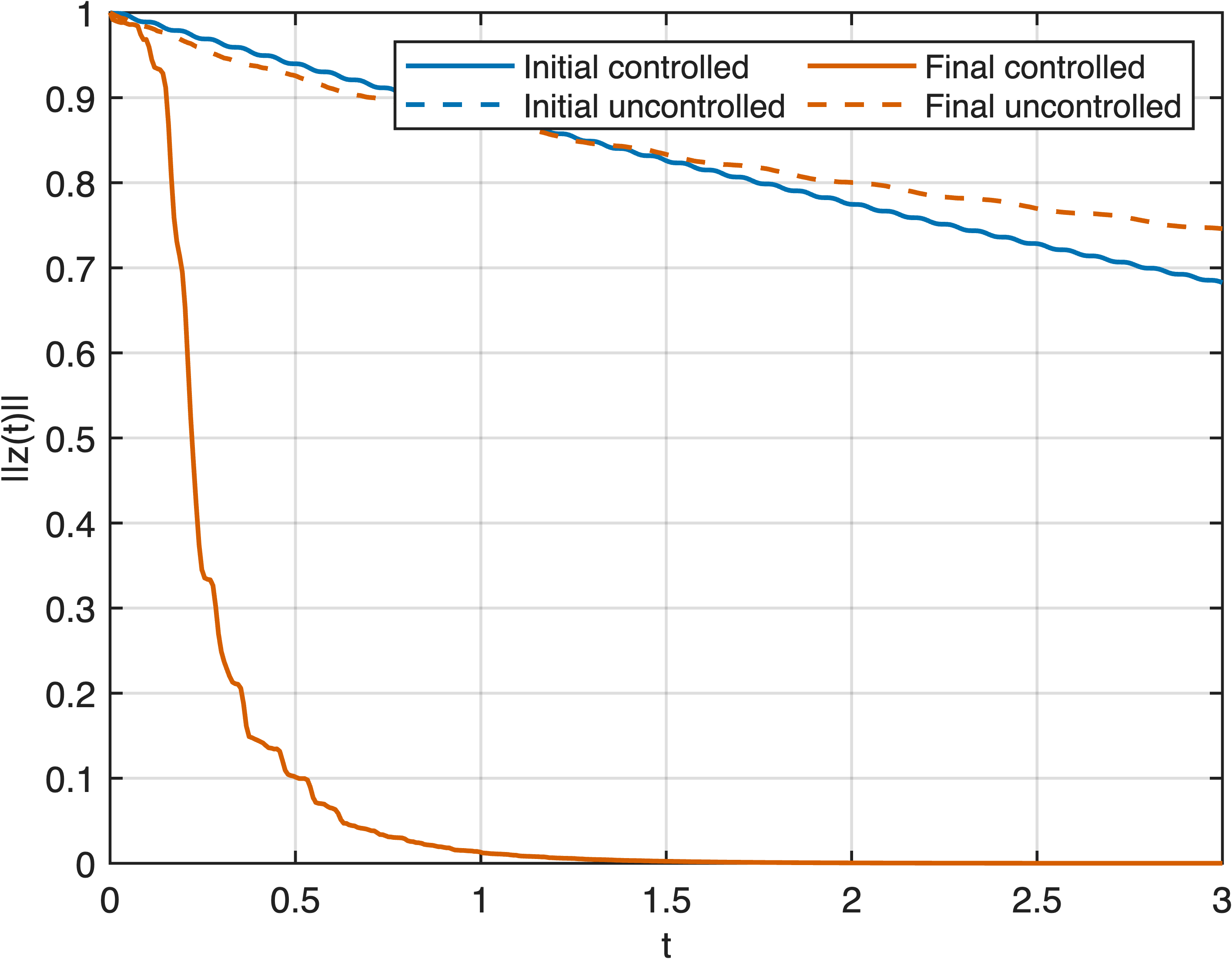}}
		\caption{Comparison of the initial and optimized beam actuators for their respective worst-case initial conditions. \protect\subref{fig:beam_controllers} Optimal controllers associated with the initial and optimized designs for respective worst-cases. \protect\subref{fig:beam_trajectories} Controlled and uncontrolled state-norm trajectories associated with the corresponding worst-case initial conditions for the two designs. Note that the controlled and uncontrolled trajectories for the initial design overlap due to ineffective control.}
		\label{fig:beam-solution-comparison}
	\end{figure}

	\begin{example}[Euler--Bernoulli Beam]
		Consider the Euler--Bernoulli beam equation
		\begin{equation*}
			w_{tt}+C_dw_{xxxxt}+\mu w_t+w_{xxxx} = b(x;\theta)u(t),
		\end{equation*}
		on $(0,1)$ with simply supported boundary conditions
		\begin{equation*}
			w(0,t)=w(1,t)=0, \quad w_{xx}(0,t)+C_dw_{xxt}(0,t)=0, \quad w_{xx}(1,t)+C_dw_{xxt}(1,t)=0.
		\end{equation*}
		The actuator has the Gaussian profile
		\begin{equation*}
			b(x;\theta) = \frac{1}{\sqrt{2\pi}\sigma} \exp\left(-\frac{|x-\theta|^2}{2\sigma^2}\right), \qquad \sigma=0.04,
		\end{equation*}
		where $\theta\in[0.05,0.95]$ is its center.
		
		We expand the displacement in the first $N_s=5$ normalized sine modes. If $q$ denotes the modal displacement, define
		\begin{equation*}
			K = \diag\left(\pi^4,16\pi^4,\ldots,N_s^4\pi^4\right), \qquad
			z =
			\begin{bmatrix}
				K^{1/2}q\\
				\dot q
			\end{bmatrix}.
		\end{equation*}
		Then $\|z\|^2=q^\top Kq+\dot q^\top\dot q$ is the beam energy, and the discretized system has
		\begin{equation*}
			A=
			\begin{bmatrix}
				0 & K^{1/2}\\
				-K^{1/2} & -C_dK-\mu I_{N_s}
			\end{bmatrix},
			\qquad
			B(\theta)=
			\begin{bmatrix}
				0\\
				\beta(\theta)
			\end{bmatrix},
		\end{equation*}
		where
		\begin{equation*}
			\beta_k(\theta) = \sqrt{2}\int_0^1b(x;\theta)\sin(k\pi x)\,dx, \qquad k=1,\ldots,N_s.
		\end{equation*}
		We take $C_d=10^{-4}$, $\mu=0.1$, $t_f=3$,
		$Q=I_{2N_s}$, and $R=10^{-2}$.
		
		The initial actuator is located near the beam midpoint, which appears reasonable but provides little authority over an antisymmetric worst-case mode \cref{fig:beam_cost}. Consequently, the controlled and uncontrolled trajectories for the initial design are nearly identical. The algorithm moves the actuator away from the midpoint to approximately $\theta=0.72$, improving its coupling to this mode. The worst-case cost decreases from $2.101$ to $0.2487$, a reduction of approximately $88.2\%$. As shown in \cref{fig:beam-solution-comparison}, the optimized actuator uses the available control authority to produce rapid decay of its worst-case state.
		\hfill$\triangleleft$
	\end{example}
	
\begin{figure}[t]
		\centering
		\subfloat[Estimated worst-case cost.]{\label{fig:burgers-2d-cost}\includegraphics[width=0.48\columnwidth]{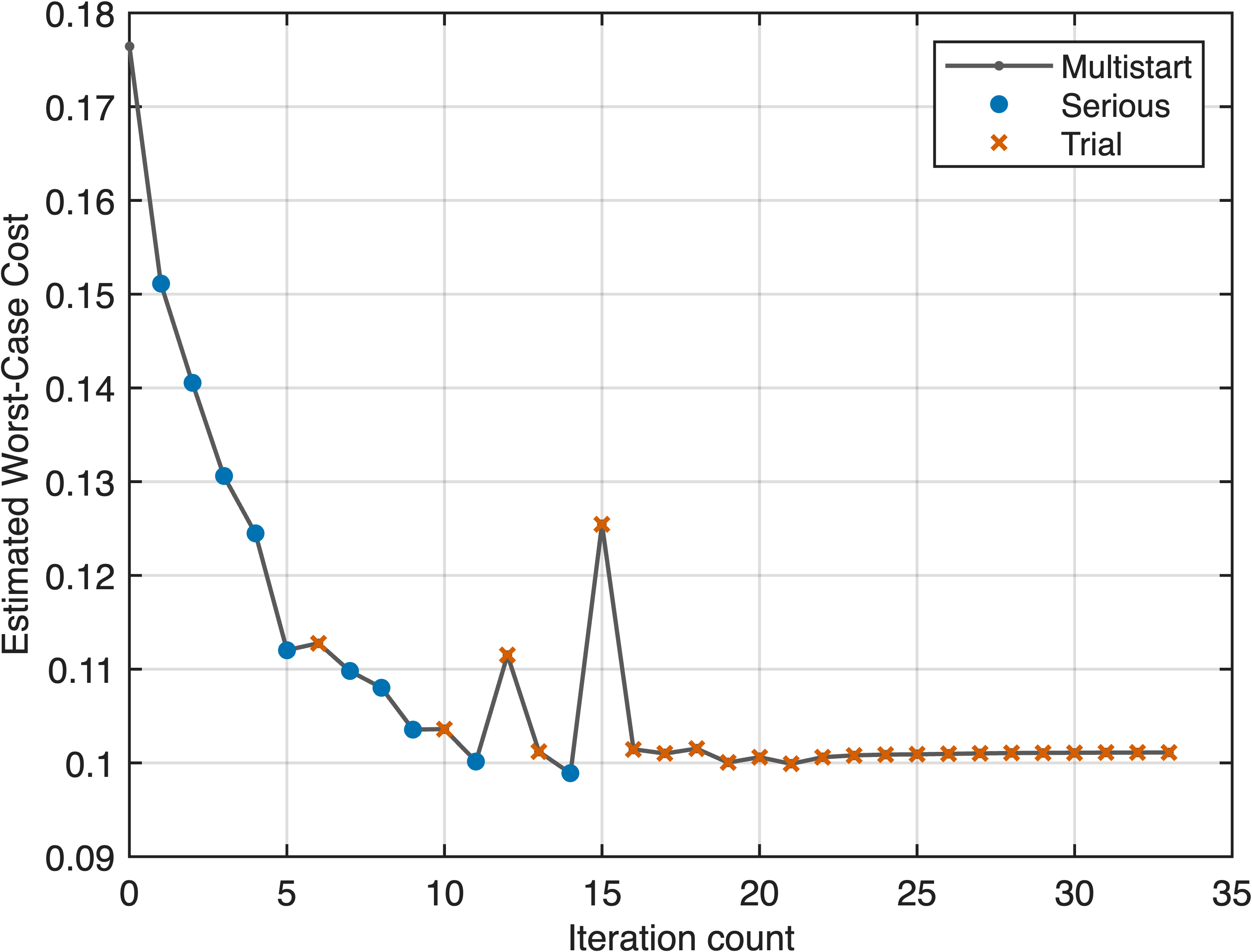}}
		\hfill
		\subfloat[Actuator coordinates.]{\label{fig:burgers-2d-design}\includegraphics[width=0.48\columnwidth]{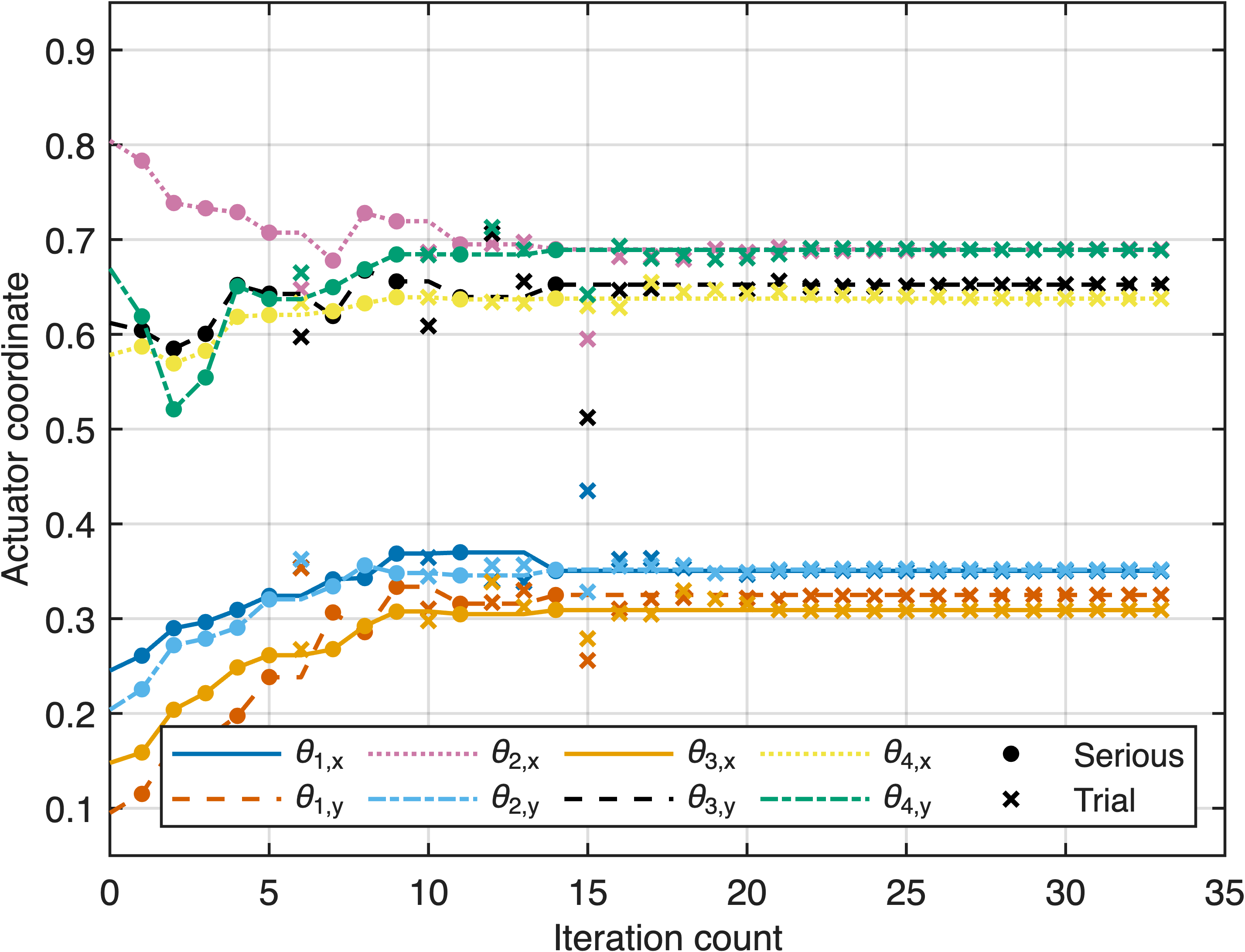}}
		\caption{Design iterations for the two-dimensional Burgers equation with four independently controlled actuators. \protect\subref{fig:burgers-2d-cost} Estimated worst-case cost at successive trial points generated by the bundle \cref{alg:bundle}. Each value is computed using the multistart search over the admissible initial conditions in \cref{alg:worst_case_armijo}; serious and null steps are indicated. \protect\subref{fig:burgers-2d-design} Evolution of the eight actuator-position components over the bundle iterations; serious and null trial points are indicated.}
		\label{fig:burgers_results}
	\end{figure}

\begin{figure}[t!]
		\centering
		\subfloat[Initial actuator profiles.]{\label{fig:burgers_initial_actuators}\includegraphics[width=0.48\columnwidth]{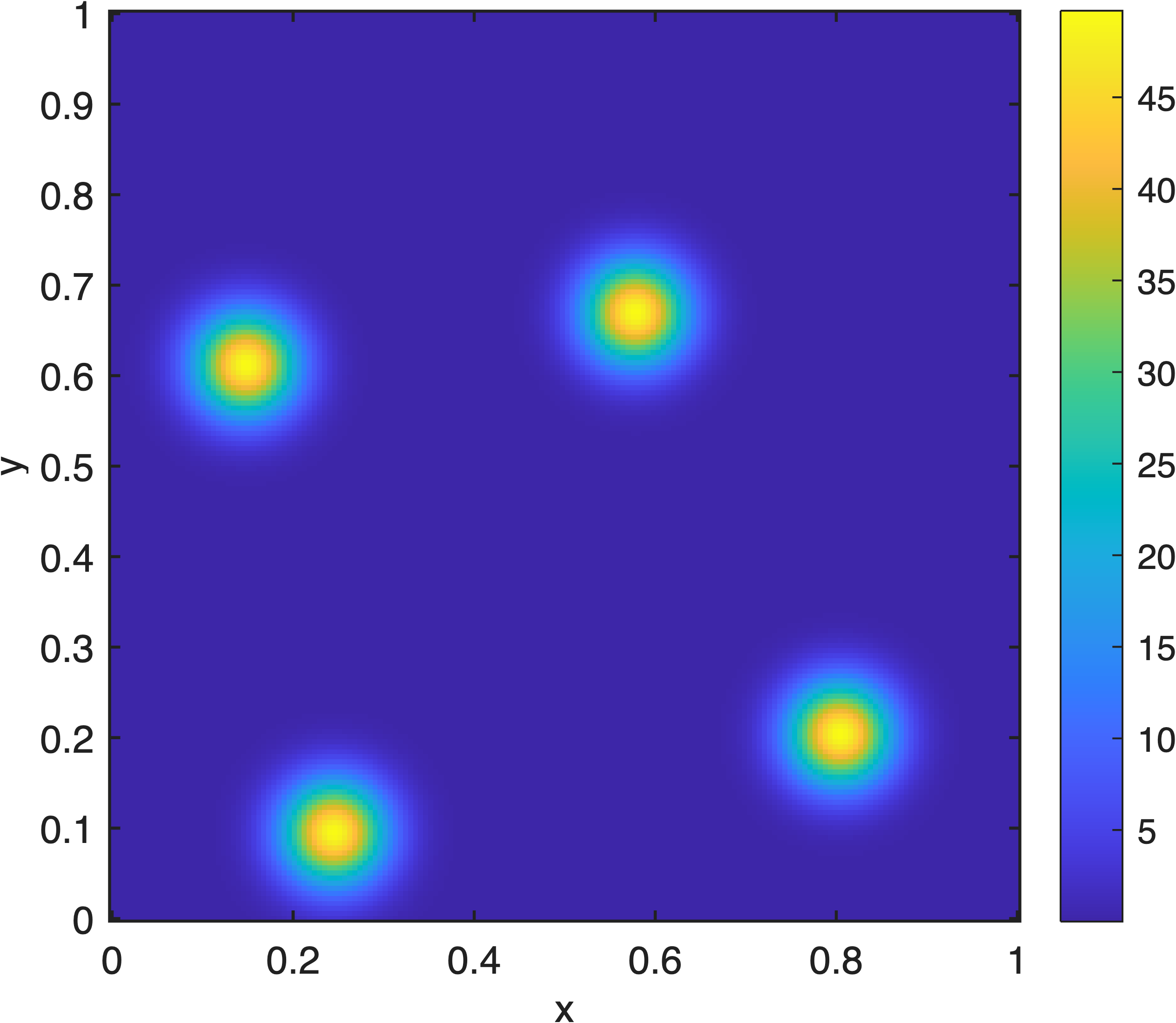}}
		\hfill
		\subfloat[Optimized actuator profiles.]{\label{fig:burgers_final_actuators}\includegraphics[width=0.48\columnwidth]{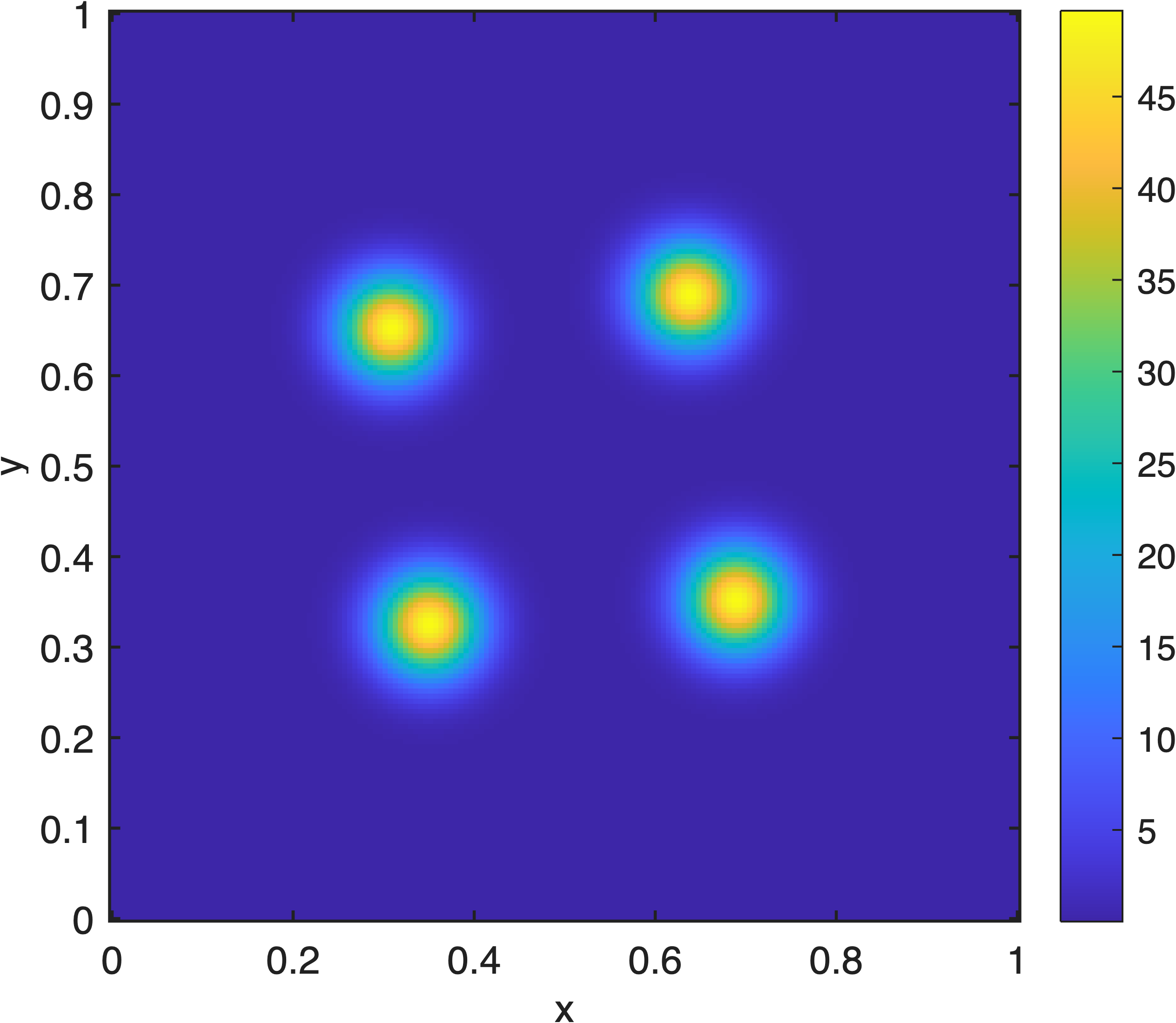}}
		
		\medskip
		
		\subfloat[Optimal controls.]{\label{fig:burgers_controllers}\includegraphics[width=0.48\columnwidth]{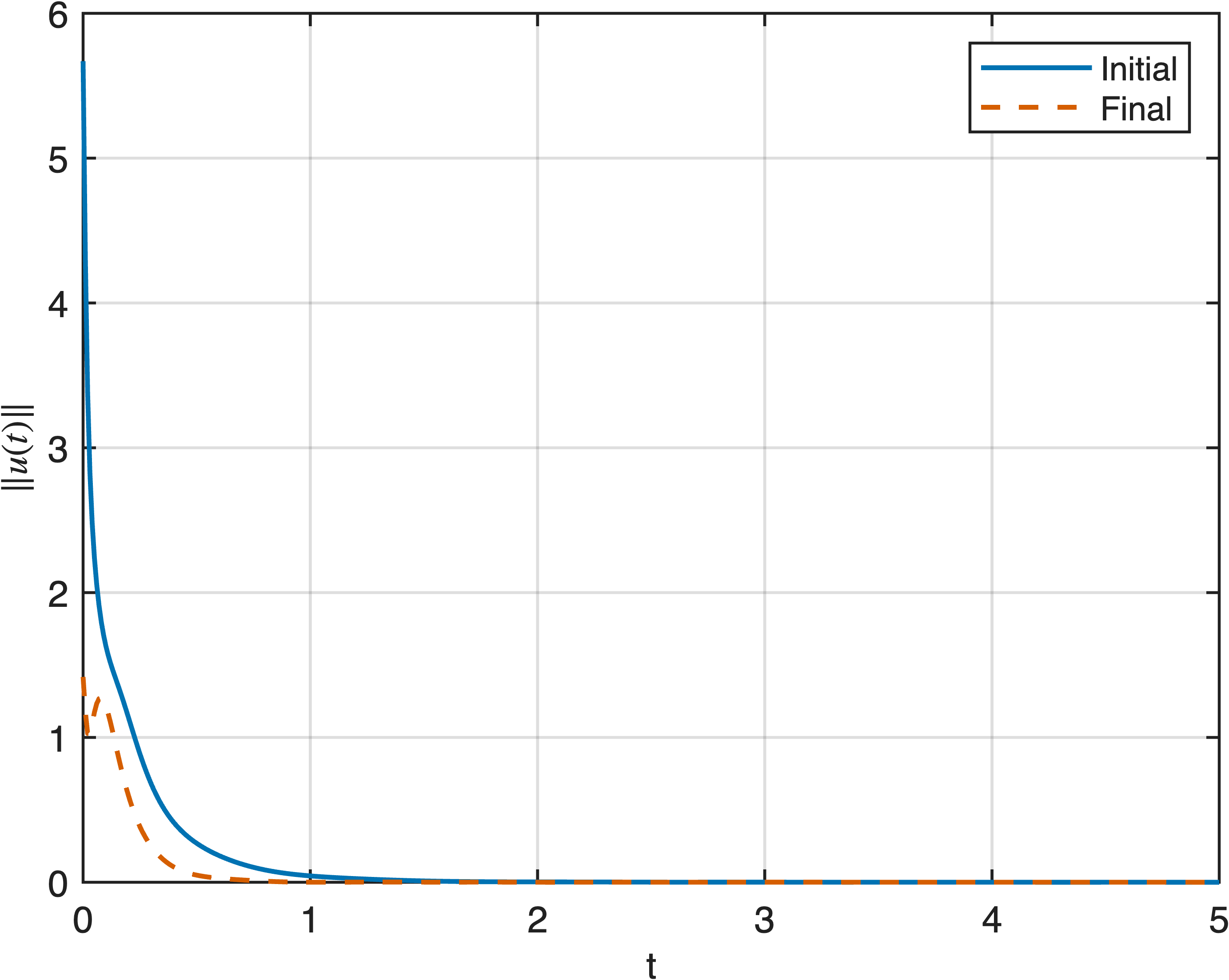}}
		\hfill
		\subfloat[State norms.]{\label{fig:burgers_trajectories}\includegraphics[width=0.48\columnwidth]{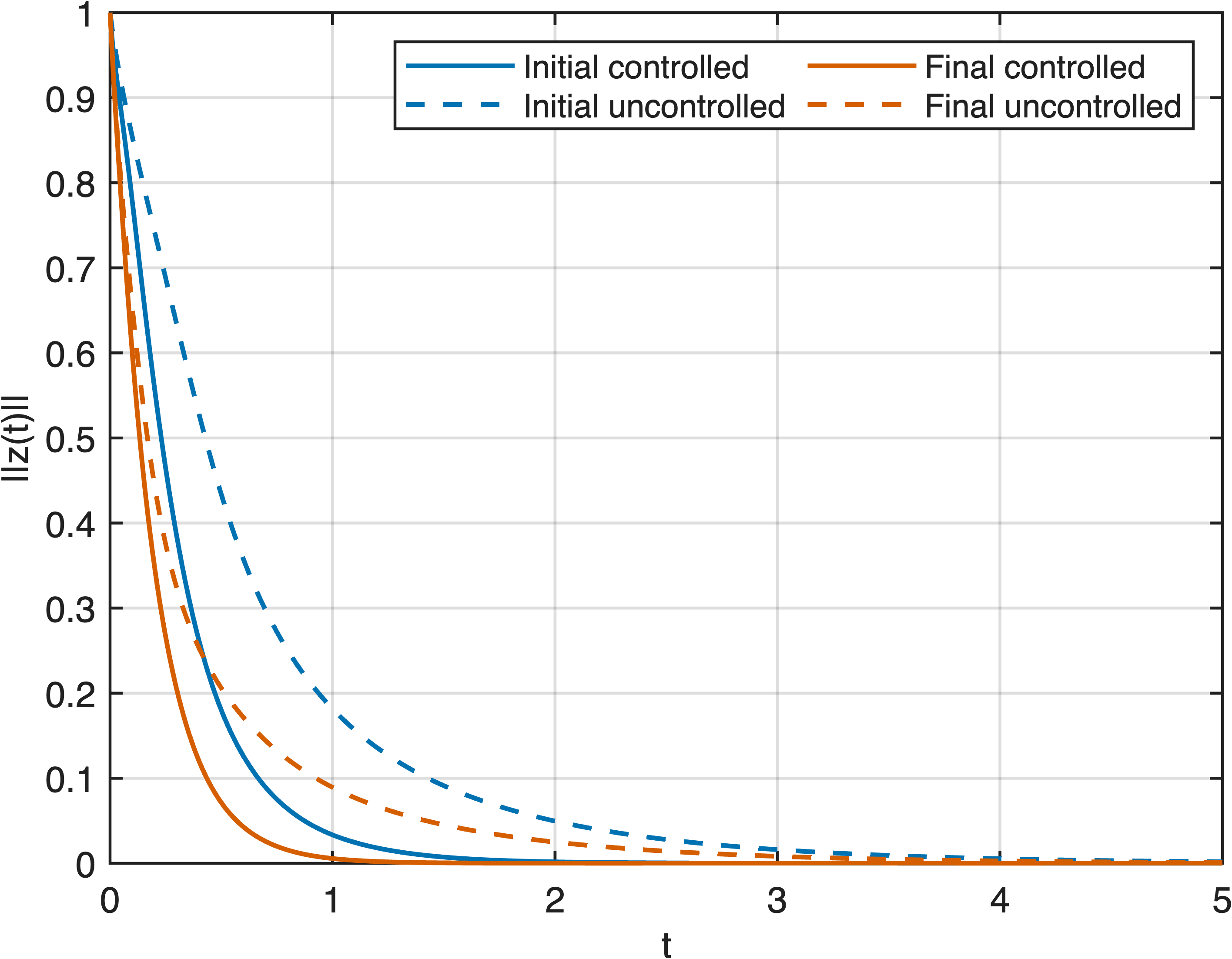}}
		\caption{Comparison of the initial and optimized four-actuator designs for their respective estimated worst-case initial conditions. \protect\subref{fig:burgers_initial_actuators} Initial Gaussian actuator profiles. \protect\subref{fig:burgers_final_actuators} Optimized Gaussian actuator profiles. \protect\subref{fig:burgers_controllers} Four independent optimal controllers associated with the initial and optimized designs. \protect\subref{fig:burgers_trajectories} Controlled and uncontrolled state-norm trajectories associated with the corresponding worst-case initial conditions for the two designs.}
		\label{fig:burgers-solution-comparison}
	\end{figure}

	\begin{example}[Nonlinear Burgers Equation]
		We consider the two-dimensional Burgers equation
		\begin{equation}
			\partial_tz = \nu\Delta z -z\left(\partial_xz+\partial_yz\right) -\gamma z +\sum_{j=1}^{N_a}b_j(x,y;\theta_j)u_j(t) \label{eq:burgers_2d}
		\end{equation}
		on $\Omega=(0,1)^2$ with homogeneous Dirichlet boundary conditions. Each actuator has an independent control input and Gaussian profile
		\begin{equation*}
			b_j(x,y;\theta_j) = \frac{1}{2\pi\sigma^2\sqrt{N_a}} \exp\left( -\frac{\|(x,y)-\theta_j\|^2}{2\sigma^2} \right),
		\end{equation*}
		where $\theta_j\in[0.05,0.95]^2$ and $\sigma=0.04$. The factor $N_a^{-1/2}$ keeps the total squared actuator strength comparable as the number of actuators changes.
		
		The system is discretized using the first $N_s=5$ sine modes in each spatial direction, giving $25$ states. We take $\nu=0.05$, $\gamma=0.1$, $t_f=5$, $Q=I_{25}$, and $R=10^{-2}I_{N_a}$. Unlike the preceding examples, the parameterized value function is not quadratic in the initial condition, so the worst-case value is estimated using the multistart oracle.
		
		For four actuators, the algorithm reduces the estimated worst-case cost from $0.1765$ to $0.09889$, a reduction of approximately $44.0\%$. As shown in Figure~\ref{fig:burgers_results}\subref{fig:burgers-2d-design}, the serious iterates initially make relatively large changes to the actuator coordinates and then stabilize, while the later null steps refine the local bundle model. The optimized design distributes the actuators more evenly across the interior of the domain, improving coverage of the dominant worst-case state directions.
		
		The optimized design produces faster controlled decay than the initial design, as shown in Figure~\ref{fig:burgers-solution-comparison}\subref{fig:burgers_trajectories}. Because the initial and optimized designs generally have different worst-case initial conditions, the plotted trajectories compare the robust performance of each design rather than their performance for a common initial state. The reported nonlinear values remain estimates because the nonconcave initial-condition problem is solved using a finite multistart search.
		\hfill$\triangleleft$
	\end{example}
	
	\subsection{Computational performance and limitations}
	
	To examine performance as the number of design variables increases, we repeat the Burgers experiment with two, four, and eight independently controlled actuators. A problem with $N_a$ actuators has $2N_a$ design variables. \Cref{tab:performance} reports the initial and final estimated worst-case costs, the numbers of serious and null bundle steps, and the wall time.
	
	The results show that the method reduces the worst-case cost in every test. For the Burgers problems, increasing the design dimension from four to sixteen produces only a moderate increase in wall time under the parallel implementation.
	
	The dominant computational cost arises from the worst-case initial-condition oracle. Each trial point in the maximization requires the solution of a nonlinear optimal-control problem, and this cost is compounded by the line search and multistart procedure. The maximization can also be nonconcave and poorly conditioned when several competing worst-case initial conditions have nearly equal values, analogous to clustered leading eigenvalues of the Riccati operator in the LQR setting.
	
	In preliminary tests, we replaced projected gradient ascent with sequential quadratic programming (SQP) and Riemannian BFGS (RBFGS) methods \cite{NumOpt_NocedalWright_2006,RBFGS_QiGallivanMichiel_2010}. RBFGS was more effective than SQP, typically requiring fewer maximization iterations and exhibiting more reliable convergence. However, both methods produced trial points that resulted in poorer warm starts for the nested optimal-control problems. The increased cost of the control solves outweighed the reduction in maximization iterations, and projected gradient ascent therefore gave the best overall runtime in our experiments. Thus, the efficiency of the oracle depends not only on its iteration count but also on preserving effective warm starts between successive control problems. This bottleneck can be avoided in the LQR setting, where the worst-case value and initial conditions can be obtained directly from the largest eigenvalue and corresponding eigenspace of the Riccati operator.
	
	\begin{table}[t]
		\centering
		\caption{Computational performance of the bundle method. Here, $n$, $m$, and $d$ denote the state, control, and design dimensions.}
		\label{tab:performance}
		\footnotesize
		\setlength{\tabcolsep}{3pt}
		\begin{tabular}{lcccccc}
			\hline
			Example & $(n,m,d)$ & $W(\theta_0)$ & $W(\theta_f)$
			& Reduction & Serious/Null & Time\\
			\hline
			Three-zone LQR
			& $(3,3,2)$ & $7.719{\times}10^{-1}$ & $6.548{\times}10^{-1}$
			& $15.2\%$ & $6/12$ & 0:00:54\\
			1D heat equation
			& $(8,1,1)$ & $5.028{\times}10^{-1}$ & $2.533{\times}10^{-1}$
			& $49.6\%$ & $5/2$ & 0:02:39\\
			Beam equation
			& $(10,1,1)$ & $2.101$ & $2.487{\times}10^{-1}$
			& $88.2\%$ & $7/13$ & 1:30:38\\
			2D Burgers, $N_a=2$
			& $(25,2,4)$ & $1.690{\times}10^{-1}$ & $1.574{\times}10^{-1}$
			& $6.9\%$ & $11/8$ & 0:47:18\\
			2D Burgers, $N_a=4$
			& $(25,4,8)$ & $1.765{\times}10^{-1}$ & $9.889{\times}10^{-2}$
			& $44.0\%$ & $10/23$ & 1:26:54\\
			2D Burgers, $N_a=8$
			& $(25,8,16)$ & $1.008{\times}10^{-1}$ & $7.530{\times}10^{-2}$
			& $25.3\%$ & $7/15$ & 0:59:49\\
			\hline
		\end{tabular}
	\end{table}

	\section{Conclusions}
	
	This paper developed a framework for worst-case optimal actuator design in infinite-dimensional semilinear systems. The problem was formulated as a nested min--max--min optimization in which the actuator is designed before the initial condition is realized and the controller subsequently responds optimally. We showed that this problem generally does not admit a saddle point and must therefore be treated in its original nested order. After establishing continuity and existence for the associated value functions, we used Clarke differentiation, Danskin-type results, and adjoint sensitivities to derive first-order optimality conditions for the worst-case initial condition and actuator design. The resulting estimates become exact when the optimal control is unique.
	
	Based on this analysis, we developed a numerical method combining a hybrid optimal-control solver, a multistart worst-case initial-condition oracle, and a quadratic BFGS bundle method. The numerical examples demonstrated that the method can reduce worst-case performance costs for both linear and nonlinear distributed-parameter systems.
	
	Although presented for a finite-dimensional design space, the analysis can be extended to a Banach design space $\mathbb K$, with design derivatives and subgradients in $\mathbb K^*$ and the Euclidean inner products in the optimality conditions replaced by the corresponding duality pairings.
	
	The analysis also assumes that the nonlinearity is a locally Lipschitz map on the state space. This excludes nonlinearities involving spatial derivatives of the state, such as the convective term of the Burgers equation, so the Burgers example in \cref{sec:numerics} is covered only after spatial discretization. Such systems could be treated in a variational setting, or with an analytic semigroup and a nonlinearity defined on a fractional power space. Because the results following \Cref{lm:reduced_cost,lm:sensitivity_continuity} use the dynamics only through these two lemmas, the extension amounts to establishing well-posedness and these two lemmas in the new setting.
	
	One viable direction for improvement of the proposed method is its computational cost, which is dominated by the worst-case initial-condition oracle. Because each oracle evaluation requires solving a nonlinear optimal-control problem, accelerating the initial-condition maximization may increase the cost of the inner solves by degrading their warm starts. Future work should therefore treat the initial-condition search and optimal-control solver as a coupled computational problem.
	
	Promising directions include adaptive inner-solve accuracy, continuation or trust-region strategies that preserve warm starts, and reduced-order, dynamic-programming, or learned surrogate approximations of the parameterized value function. Such approximations could screen candidate initial conditions or guide the search before refining the most promising candidates with the full model. Developing reliable error bounds, certificates and convergence results for the resulting worst-case values and optimal design also remains an important challenge.
	
	\appendix
	\section{Generalized derivatives} \label{app:clarke-background}
	
	This appendix summarizes the standard Clarke definitions and results used in this paper. Details can be found in \cite[Ch.~10]{Clarke_2013}.
	
	Throughout this appendix  $X$ is an open subset of a real Hilbert space $\X$, and $J:X\to\R$ is   a locally Lipschitz functional.
	
	\begin{definition}
		The \emph{Clarke generalized directional derivative} of $J$ at $x$ in direction $h$ is
		\begin{equation*}
			d^cJ(x;h) := \limsup_{\substack{y\to x\\ \alpha\downarrow0}} \frac{J(y+\alpha h)-J(y)}{\alpha}.
		\end{equation*}
		For a function of several variables, say $x=[x_1, \ldots x_n] $, $d_{x_1} ^cJ$  denotes the generalized derivative with all other variables held fixed. In particular, $d_{x_1} ^cJ(x;h_1)$ is defined using $J(\cdot,[x_2..x_n])$; it need not equal $d^cJ(x;(h_1,0))$, which also allows all other components of $x$ to vary.
		
		The \emph{Clarke subdifferential} is the set
		\begin{equation*}
			\partial^c J(x) := \{\xi\in\X:\gen{\xi,h}_{\X}\leq d^cJ(x;h),\ \forall h\in\X\}.
		\end{equation*}
		Equivalently, $d^cJ(x;h)=\max_{\xi\in\partial^c J(x)}\gen{\xi,h}_{\X}$.
	\end{definition}
	As for the generalized directional derivative, for a functional of several variables $\partial_{x_1} ^c J$ is not necessarily equal to $\partial_x^c J .$
	\begin{definition}
		The functional $J$ is \emph{Clarke regular} at $x$ if, for every $h\in\X$, the directional derivative
		\begin{equation*}
			dJ(x;h):=\lim_{\alpha\downarrow0} \frac{J(x+\alpha h)-J(x)}{\alpha}
		\end{equation*}
		exists and equals $d^cJ(x;h)$.
	\end{definition}
	
	\begin{proposition}\cite[Ex.~10.4, Thm.~10.8]{Clarke_2013}
		If $J$ is Fr\'echet differentiable at $x\in X$ then $\nabla J(x) \in \partial^c J(x)$. Furthermore, if $J$ is continuously Fr\'echet differentiable in a neighbourhood of $x\in X$, then $\{\nabla J(x) \} = \partial^c J(x)$.
	\end{proposition}
	
	\begin{theorem}[Clarke stationarity {\cite[Prop.~10.36]{Clarke_2013}}]\label{thm:clarke_stationary}
		Let $C\subset X$ be nonempty, closed, and convex. If $x^\circ\in C$ is a local minimizer of $J$ over $C$, then
		\begin{equation*}
			0\in\partial^c J(x^\circ) + N_C(x^\circ), \qquad N_C(x) := \{\xi\in\X:\gen{\xi,y-x}_{\X}\leq0,\ \forall y\in C\}.
		\end{equation*}
	\end{theorem}
	
	\section*{Code availability}
	All code is available at \url{https://github.com/Trnewton/WorstDesignCode.git}.
	
	\section*{Acknowledgments}
	During the preparation of this work, the authors used Claude to assist with editing the manuscript, identifying and summarizing relevant literature, and generating code for the numerical experiments. All LLM-assisted output was reviewed, verified, and revised by the authors, who take full responsibility for the content of the publication.
	
	\bibliographystyle{siamplain}
	\bibliography{ref}
	
\end{document}